\documentclass{amsart}

\usepackage{tikz}\usetikzlibrary{arrows.meta, decorations.markings, braids}
\usepackage[shortlabels]{enumitem}
\usepackage{hyperref}
\newtheorem{theorem}{Theorem}[section]
\newtheorem{lemma}[theorem]{Lemma}
\newtheorem{proposition}[theorem]{Proposition}
\theoremstyle{definition}
\newtheorem{definition}[theorem]{Definition}
\newtheorem{example}[theorem]{Example}
\newtheorem{corollary}[theorem]{Corollary}
\theoremstyle{remark}
\newtheorem{remark}[theorem]{Remark}
\newcommand{\Hom}{\operatorname{Hom}}
\newcommand{\Ext}{\operatorname{Ext}}
\newcommand{\ext}{\operatorname{ext}}
\newcommand{\ind}{\operatorname{ind}}

\newcommand{\End}{\operatorname{End}}
\renewcommand{\mod}{\operatorname{mod}}
\usepackage{stmaryrd}
\newcommand{\lsym}{\llparenthesis}
\newcommand{\rsym}{\rrparenthesis}
\usepackage{amssymb}

\newcommand{\hide}[1]{}

\title[Skew-symmetrizable cyclically ordered quivers]{A skew-symmetrizable extension of the theory of cyclically ordered quivers}
\author{Scott Neville}
\author{Hugh Thomas}

\begin{document}

\begin{abstract} 
We establish that the theory of cyclically ordered quivers of Fomin and Neville extends to skew-symmetrizable cluster algebras.
If one equips a skew-symmetrizable cluster with a cyclic ordering, then the resulting proper mutation class of the cyclically ordered cluster has several invariants.
If the cyclic ordering is \emph{totally proper} then these invariants becomes fully-fledged mutation invariants of the original cluster algebra. 
We show that mutation-acyclic skew-symmetrizable cluster algebras are totally proper, by making contact with an approach to categorification due to Speyer and Thomas.
Further, we show that there is a natural \emph{linear} order on these matrices.
In the skew-symmetric case, this recovers a result of Neville.
Our results give new mutation invariants for many classes of skew-symmetrizable cluster algebras, and extend tests for mutation-acyclicity to this setting.
\end{abstract}

\maketitle

In the theory of cluster algebras, mutations of matrices play an essential part.
Each \emph{skew-symmetrizable} matrix (a matrix such that the rows can be rescaled to create a skew-symmetric one) determines a cluster algebra.
Two cluster algebras are isomorphic only if their matrices are mutation equivalent. 
Fomin and Neville showed that many skew-symmetric matrices have new and powerful mutation invariants in \cite{FN}.
The main object of their study are matrices equipped with a cyclic ordering of their rows/columns.
For such \emph{cyclically ordered matrices}, they define an upgraded notion of mutation called \emph{proper mutation}, which mutates the matrix in the usual way and simultaneously alters the cyclic ordering.
Proper mutations are only defined when the cyclic ordering satisfies a local rule.
A cyclically ordered matrix is called \emph{totally proper} if every sequence of mutations can be performed as proper mutations.
In the case of totally proper matrices, invariants of the cyclically ordered matrices become mutation invariants of the skew-symmetric matrices themselves. (There is at most one cyclic ordering that can make a skew-symmetric matrix totally proper.)

A skew-symmetric matrix is \emph{acyclic} if it is the signed adjacency matrix of a graph without oriented cycles.
Neville \cite{N} showed that all acyclic skew-symmetric matrices have a totally proper cyclic ordering, and so have new mutation invariants.
These invariants can be used to quickly show many matrices are not mutation equivalent to an acyclic one.

In this paper, we generalize the results of both \cite{FN, N} to the setting of skew-symmetrizable matrices. 
We recover and substantially generalize \cite{N}'s main theorem by means of exceptional sequences. 
Curiously, exceptional sequences have an intrinsic \emph{linear} ordering of the indices. 
Motivated by this, and the relative computational simplicity of linear orderings, we state our results (as far as possible) in terms of matrices equipped with a linear ordering of the vertices. 
We can always `close up' a linear ordering to get a cyclic ordering.

Our mutation invariants are natural generalizations of those in \cite{FN}.
We construct an upper triangular \emph{companion matrix} (not necessarily unipotent) for each linearly ordered matrix in Definition~\ref{def:companion}.
(This matrix encodes all of the information, up to isometry, of an associated \emph{bilinear lattice}, as defined abstractly by \cite{HK}.)
The integral congruence class of this matrix is a powerful but difficult to work with invariant.
We can recover more computationally tractable mutation invariants (such as the integral similarity class of the companion matrix, or the \emph{Alexander polynomial}: the characteristic polynomial of this class) from the integral congruence class.

The combinatorics of skew-symmetrizable matrices are sufficiently similar to the skew-symmetric case that many results and arguments generalize without modification. 
In particular, the definition of a \emph{proper} index (and matrix) is essentially the same as in \cite{FN}, and the same arguments show that:
there is at most one totally proper cyclic ordering (up to wiggle equivalence) of any skew-symmetrizable matrix;
we can compute a candidate totally proper cyclic ordering, if one exists, using linear programming;
and for matrices which are \emph{complete} (meaning there are no $0$ entries off the diagonal), mutations preserve properness as long as the resulting matrix avoids a certain sign pattern.

Little has been previously established regarding mutation invariants of skew-symmetrizable matrices. 
As with skew-symmetric matrices, the determinant and rank of the matrix are mutation invariants~\cite{FWZ}.
For $3 \times 3$ matrices, a generalization of the \emph{Markov invariant} from the skew-symmetric case was discovered by in~\cite[Definition 4.3]{ASM3} (a very similar definition in this paper is attributed to T.~Nakanishi), and is closely related to determinants which appear in~\cite{SSM3}. 
Recently, two (conjecturally binary) mutation invariants were discovered for skew-symmetrizable matrices in~\cite{HM}. 
One of these invariants seems to be closely related to our invariants.
For further details, see Proposition~\ref{prop:elementary invariants} and the surrounding discussion.
We note that each of these invariants do not require any additional order or properness conditions; on the other hand, these invariants do not distinguish very many mutation classes of matrices.

As part of our study of proper mutation, we rely heavily on a \emph{signed braid group} action on bilinear lattices, and thus on their companion upper triangular matrices. 
We note there is a lively study of the braid group orbits of this action on \emph{unipotent} matrices, but we are unaware of a similar study of the generalized action. 

The paper proceeds as follows.
In Section~\ref{sec:prelim}, we introduce notation and recall the necessary background from \cite{FN}, with a focus on linearly ordered matrices. 
We note in particular the definition of proper mutation in Definition~\ref{def:proper mutation} and of exceptional sequences of roots in Definition~\ref{def:exceptional for lattices}. 
In Section~\ref{sec:braid orbit} we show how to modify the construction of the unipotent companion for cyclically ordered quivers to the skew-symmetrizable setting, and prove that the signed braid group orbit of our companion matrix is a proper mutation class invariant in Theorem~\ref{thm:proper mutation class is in braid orbit}.
In Section~\ref{sec:invariants} we explain and give several examples of the proper mutation invariants we can construct from the braid group orbit of our companion matrix. 
This includes the integral congruence class of the companion matrix, as well as generalizations of the Alexander polynomial and Markov invariant from \cite{FN}.
In Section~\ref{sec:hereditary and categorification} we continue our review of previous work, now with an emphasis on the representation theory of hereditary algebras and \cite{ST}.
This section is essential for our proof of our main result in the following section. 
In Section~\ref{sec:acyclic totally proper} we prove that all mutation acyclic skew-symmetrizable matrices are totally proper (Theorem~\ref{thm:acyclic totally proper}), and thus have powerful new mutation invariants.
Section~\ref{sec:finite type} reports on computations for two kinds of finite-mutation-type skew-symmetrizable matrices. First, we consider the exceptional ones in the classification of finite-mutation-type skew-symmetrizable non-skew-symmetric matrices from \cite{FST}. Some of these classes are mutation-acyclic (and thus covered by the main theorem of Section~\ref{sec:acyclic totally proper}), but some are not.
We confirm that each such class has a totally proper cyclic ordering, and compute their Alexander polynomials. We also discuss totally proper cyclic orderings and compute the Alexander polynomials for the finite-mutation-type skew-symmetrizable matrices which are not skew-symmetric.
One large family of skew-symmetrizable matrices arises from taking a \emph{global folding} of a skew-symmetric matrix. Section~\ref{sec:folding} discusses this construction, and uses it to give a second proof that mutation-acyclic matrices are totally proper by reducing to \cite{N}. 
Section~\ref{sec:more totally proper} includes additional families of totally proper matrices.
Finally, in Section~\ref{sec:bilinear forms for exceptional} we note an unusual inequality satisfied by any bilinear form arising from an exceptional sequence.

\section{Preliminaries/Definitions}
\label{sec:prelim}

In this section, we review, restate, and reprove a range of relevant results. We include many examples.
We first cover skew-symmetrizable matrices. 
Then in Subsection~\ref{subsec:LOM} we will generalize and rephrase the definitions used for cyclically-ordered quivers \cite{FN}. 
In particular, we define the two notions of proper mutation we will need in Definition~\ref{def:proper mutation}, and the conditions they depend on in Proposition~\ref{prop:block proper char}.
In Subsection~\ref{subsec:bilinear lattices} we define bilinear lattices, following \cite{HK}.

For an $n \times n$ matrix $B$ and a permutation $\sigma \in S_n$, let $\sigma(B)$ denote $B$ with rows and columns rearranged according to $\sigma$, that is: $\sigma(B)_{ij} = B_{\sigma(i)\sigma(j)}$.

\begin{definition}
\label{def:skew-symmetrizable}
An $n \times n$ matrix $B$ is \emph{skew-symmetrizable} if there exists an invertible diagonal matrix $D = \operatorname{diag}(d_1, \ldots, d_n)$ such that $DB$ is skew-symmetric ($DB = -B^T D$).
\end{definition}

\begin{definition}
\label{def:acyclic and connected}
To each skew-symmetrizable matrix $B = (b_{ij})$ we define a simple directed graph $K(B)$ with vertex set $[n]$ and edges oriented $i \rightarrow j$ 
whenever $b_{ij} > 0$. 
We say $B$ is \emph{connected} (resp. \emph{acyclic}) if $K(B)$ is connected (resp. acyclic).

The diagonal matrix $D$ such that $DB = -B^T D$ is not uniquely determined, for example we could multiply both sides by a scalar.
If~$D$ has non-negative integer entries with gcd $1$ on each connected component of $K(B)$, we call $D$ the \emph{skew-symmetrizing} matrix of~$B$.
The skew-symmetrizing matrix of $B$ is unique. 

When $B$ is skew-symmetric, the \emph{quiver} $Q(B)$ associated to $B$ is the directed graph oriented as above and with $|b_{ij}| = |b_{ji}|$ edges between $i$ and $j$. 
\end{definition}

\begin{definition}
\label{def:mutation}
The mutation of an $n\times n$ skew-symmetrizable matrix $B = (b_{ij})$ at index $k \in [n]$ is the skew-symmetrizable matrix $\mu_k(B)= (b_{ij}')$ with:
$$ b'_{ij} = \begin{cases} -b_{ij} & \text{if }k \in \{i,j\};\\ 
b_{ij} + b_{ik} b_{kj} & \text{if } b_{ik}>0 \text{ and } b_{kj} > 0;\\
b_{ij} - b_{ik} b_{kj} &  \text{if } b_{ik}<0 \text{ and } b_{kj} < 0;\\
b_{ij} & \text{otherwise.}\end{cases}$$
There is another way of computing $\mu_k(B)$. Fix $\epsilon \in \{-1,1\}$, then: 
$$\mu_k(B) = (J + E) B (J + F),$$
where $J$ is the $n \times n$ identity matrix except with a $-1$ in the $k$th diagonal entry, $F$ is the matrix whose only nonzero entries are in the $k$th row, where $F_{ik} = \max(0, \epsilon b_{ik})$, and $E = D F^{T} D^{-1}$~\cite[Theorem~2.8.3]{FWZ}. 

The skew-symmetrizing matrix of $\mu_k(B)$ is the same as the skew-symmetrizing matrix of $B$. 
We say two matrices are \emph{mutation-equivalent} if they are related by a sequence of mutations.
Mutation is an involution, $\mu_k (\mu_k(B)) = B$, so mutation equivalence is an equivalence relation.
We say that $B$ is \emph{mutation-acyclic} if there is some mutation equivalent matrix which is acyclic.
\end{definition}

\begin{example}
\label{eg:small B}
The following matrix is skew-symmetrizable with skew-symmetrizing matrix $D=\operatorname{diag}(2,1,4)$:
$$B = \begin{pmatrix} 0 & 1 & 2 \\ -2 & 0 & 8 \\ -1 & -2 & 0  \end{pmatrix}.$$
Mutation at $2$ produces the matrix $\mu_2(B)$:
$$\begin{pmatrix}
0 & -1 & 2+(8)(1) \\
2 & 0 & -8 \\
-1-(-2)(-2) & 2 & 0
\end{pmatrix},
$$
and now mutating at $3$ gives $B' = \mu_3 \circ \mu_2(B)$:
$$\begin{pmatrix} 0 & 19 & -10 \\ -38 & 0 & 8 \\ 5 & -2 & 0  \end{pmatrix}.$$
All of $B, \mu_2(B)$, and $B'$ are mutation equivalent, and have the same skew-symmetrizing matrix $D$.
\end{example}

\begin{example}
\label{eg:simple directed graph}
Let $B,B'$ be as in Example~\ref{eg:small B}. 
The simple directed graphs $K(B), K(B')$ respectively are:
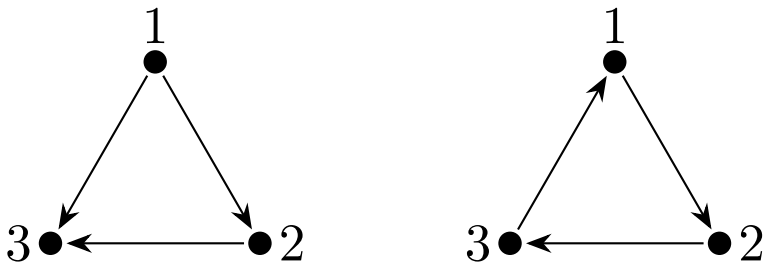
\begin{center}
\begin{tikzpicture}
	\filldraw[black] (0,0)++(90:0.8cm) circle (2pt) node[above] {$1$} coordinate (i);
	\filldraw[black] (0,0)++(-30:0.8cm) circle (2pt) node[ right] {$2$} coordinate (j);
	\filldraw[black] (0,0)++(210:0.8cm) circle (2pt) node[left ] {$3$} coordinate (k);

	\draw[black, -{Stealth}, shorten >=3pt, shorten <= 3pt] (i) -- (j);
	\draw[black, -{Stealth}, shorten >=3pt, shorten <= 3pt] (i) -- (k);
	\draw[black, -{Stealth}, shorten >=3pt, shorten <= 3pt] (j) -- (k);
\end{tikzpicture}
\quad \quad
\begin{tikzpicture}
	\filldraw[black] (0,0)++(90:0.8cm) circle (2pt) node[above] {$1$} coordinate (i);
	\filldraw[black] (0,0)++(-30:0.8cm) circle (2pt) node[ right] {$2$} coordinate (j);
	\filldraw[black] (0,0)++(210:0.8cm) circle (2pt) node[left ] {$3$} coordinate (k);

	\draw[black, -{Stealth}, shorten >=3pt, shorten <= 3pt] (i) -- (j);
	\draw[black, -{Stealth}, shorten >=3pt, shorten <= 3pt] (k) -- (i);
	\draw[black, -{Stealth}, shorten >=3pt, shorten <= 3pt] (j) -- (k);
\end{tikzpicture}
\end{center}
Thus $B$ is acyclic while $B'$ is not. However, $B'$ is mutation-acyclic (because it is mutation equivalent to $B$). 
\end{example}

A mutation invariant is a function of skew-symmetrizable matrices which does not change under mutation.
We quickly mention a few known invariants.

\begin{proposition}
\label{prop:elementary invariants}
Let $B$ be a skew-symmetrizable matrix and $i$ an index.
Then: 
\begin{enumerate}
\item $\det(B) = \det(\mu_i(B))$~\cite{FWZ}; 
\item the rank of $B$ is the same as the rank of $\mu_i(B)$~\cite{FWZ}; 
\item if $D$ is the skew-symmetrizing matrix of $B$ then it is also the skew-symmetrizing matrix of $\mu_i(B)$~\cite{FWZ}; 
\item the gcd of the entries in a given row or column of $B$ is preserved by mutation~\cite{SSS3}. 
\end{enumerate}
\end{proposition}

See also Example~\ref{eg:3 vertex markov invariant} and Definition~\ref{def:mod4 invariant}.

\begin{definition}
\label{def:mutation class tree}
Let $\mathbb{T}_n$ be an $n$ regular tree whose edges are labelled by the integers $1,\ldots,n$ so that each vertex is incident to exactly one edge labelled $i$ for each $i \in [n]$. The tree $\mathbb{T}_n$ always comes with a distinguished vertex $t_0$.
A cluster algebra has a distinguished set of clusters, which are organized into seeds indexed by the vertices $t \in \mathbb{T}_n$.
Part of the data of a seed is a skew-symmetrizable matrix $B^t$ (a seed also includes cluster variables, but we will not need these). 
If $t' \stackrel{i}{\text{---}} t$ then $B^{t'} = \mu_i(B^t)$.
Thus, specifying a single skew-symmetrizable matrix $B^{t_0}$ determines every other~$B^t$.
\end{definition}

\subsection{Linearly ordered matrices}
\label{subsec:LOM}
In this section we restate (and slightly generalize) the definitions used for cyclically ordered quivers from \cite{FN} for our setting.

\begin{definition}
\label{def:linearly ordered cluster}
A \emph{linearly ordered matrix} $(B, \prec)$ is an $n \times n$ skew-symmetrizable matrix $B$ equipped with a linear ordering $\prec$ of the indices $[n]$. 
\end{definition}

\begin{definition}
\label{def:wiggle}
Suppose that the indices $i,j$ of a linearly ordered matrix $(B,\prec)$ satisfy $b_{ij}=0$ and there are no indices $v$ with $i \prec v \prec j$ (that is, $i,j$ are not adjacent in $K(B)$ and $i\prec j$ is a covering pair).
Then the \emph{wiggle} at indices $i,j$ is a transformation which fixes the matrix $B$ and replaces the linear order with a new one $\prec'$, which agrees with $\prec$ except that $j \prec' i$. 
We say two linearly ordered matrices are \emph{wiggle equivalent} if they are related by a sequence of wiggles.
\end{definition}

\begin{remark}
This is a more restrictive operation than wiggles on cyclically ordered quivers. 
Specifically, we do not allow the transposition of the maximal $i$ and minimal~$j$ elements even if $b_{ij}=0$.
\end{remark}

\begin{example}
\label{eg:G2**}
The following $4 \times 4$ matrix (of type $G_2^{(*,*)}$, see \cite{FST}): 
\begin{equation*}
B = \begin{pmatrix}
0 & -1 & 2 & -1\\
1 & 0&-1&0\\
-2&1&0&1\\
3&0&-3&0
\end{pmatrix}.
\end{equation*}
with linear ordering $1\prec2\prec3\prec4$ is the only linearly ordered matrix in its wiggle equivalence class. 
The linearly ordered matrix $(B, 1\prec2\prec4\prec3)$ is wiggle equivalent to $(B, 1\prec4\prec2\prec3)$.
\end{example}

\begin{definition}
\label{def:cyclic shift}
A cyclic shift of a linear order $i_1 \prec i_2  \prec \cdots \prec i_n$ is a linear order $i_k \prec i_{k+1}\prec \cdots \prec i_n \prec i_1 \prec \cdots \prec i_{k-1}$.
We say $(B, \prec')$ is a cyclic shift of $(B, \prec)$ if $\prec'$ is a cyclic shift of $\prec$. 
\end{definition}

\begin{example}
Continuing Example~\ref{eg:G2**}, note that the linear order $4\prec'3\prec'1\prec'2$ is a cyclic shift of $1\prec2\prec4\prec3$, however the wiggle equivalence class of $(B, \prec')$ has only one member, while the wiggle equivalence class of $(B, \prec)$ has $2$. 
\end{example}

\begin{definition}
A \emph{cyclic ordering} of a matrix is a cyclic-shift equivalence class of linear orderings.
A cyclically ordered matrix is a matrix equipped with cyclic ordering of the indices.
\end{definition}

We will generally work directly with linearly ordered matrices.

\begin{definition}
\label{def:proper}
Fix a linearly ordered matrix $(B, \prec)$. 
An index $i$ is \emph{proper} in $(B, \prec)$ if there is some cyclic shift $\prec'$ of $\prec$ such that $i \rightarrow k$ implies $i \prec' k$ and $j \rightarrow i$ implies $j \prec' i$. 

In $K(B)$ (Definition~\ref{def:acyclic and connected}), this corresponds to requiring that all oriented paths through $i$ make 'right turns': there is some cyclic shift $\prec'$ of $\prec$ such that $j \rightarrow i \rightarrow k$ implies $j \prec' i \prec' k$. See Example~\ref{eg:proper}.

A linearly ordered matrix is \emph{proper} if every index can be made proper by a sequence of wiggles and cyclic shifts.
A linearly ordered matrix is \emph{linearly proper} if every index can be made proper with a sequence of wiggles.
\end{definition}

\begin{remark}
For linearly ordered matrices, the distinction between properness and linear properness is somewhat subtle. For properness, for each vertex $i$, it must be possible to arrange that $i \rightarrow k$ implies $i \prec' k$ and $j \rightarrow i$ implies $j \prec' i$ by means of wiggles and cyclic shifts. For linear properness, it must be possible to arrange the same thing using wiggles and \emph{then} cyclic shifts. 
\end{remark}

\begin{example}
\label{eg:proper}
Figure~\ref{fig:proper} shows the diagram of the matrix $B$ from Example~\ref{eg:G2**}, equipped with the cyclic ordering which, as an equivalence class of linear orders, consists of the cyclic shifts of $1 \prec 2 \prec 3 \prec 4$. 
\begin{figure}[ht]
\begin{tikzpicture}[scale=1pt]
	\draw[black, dashed, decoration={markings, mark=at position 0.15 with {\arrow{<}}}, postaction={decorate}] (0,0) circle (1.5cm);
	\filldraw[red] (0,0)++(90:1.5cm) circle (2pt) node[above] {$1$} coordinate (i);
	\filldraw[red] (0,0)++(0:1.5cm) circle (2pt) node[ right] {$2$} coordinate (j);
	\filldraw[red] (0,0)++(-90:1.5cm) circle (2pt) node[below ] {$3$} coordinate (k);
	\filldraw[black] (0,0)++(180:1.5cm) circle (2pt) node[ left] {$4$} coordinate (l);

	\draw[black, -{stealth[scale=1.4]}, shorten >=3pt, shorten <= 3pt] (j) -- (i);
	\draw[black, -{stealth[scale=1.4]}, shorten >=3pt, shorten <= 3pt] (i) -- (k);
	\draw[black, -{stealth[scale=1.4]}, shorten >=3pt, shorten <= 3pt] (l) -- (i);
	\draw[black, -{stealth[scale=1.4]}, shorten >=3pt, shorten <= 3pt] (k) -- (j);
	\draw[black, -{stealth[scale=1.4]}, shorten >=3pt, shorten <= 3pt] (k) -- (l);
\end{tikzpicture}
\caption{Only index $4$ is proper, while indices $1,2,$ and $3$ are not.}
\label{fig:proper}
\end{figure}
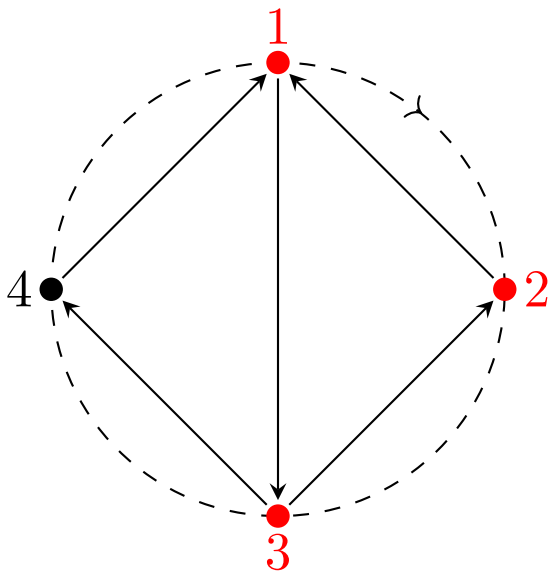

Any linear ordering that is a cyclic shift of $1\prec3\prec2\prec4$ is both a proper and linearly proper ordering for $B$. 
\end{example}

We give the following alternative characterization of proper indices in a linearly ordered matrix.

\begin{proposition}
\label{prop:block proper char}
Suppose index $i$ is proper in $(B, \prec)$. Then there is another index~$j$ such that: 
\begin{enumerate}
\item[$(+)_i$:] $i \preceq j$ and $b_{ik} \begin{cases} \geq 0 & \text{ if } i \prec k \preceq j, \\ \leq 0 & \text{ else;} \end{cases}$ or \medskip
\item[$(-)_i$:] $j \preceq i$ and $b_{ik} \begin{cases} \leq 0 & \text{if } j \preceq k \prec i, \\ \geq 0  & \text{else.} \end{cases}$
\end{enumerate}
In other words, when $B$ is written in the linear order $\prec$ then the positive (resp. negative) entries of row $i$ form a contiguous block that starts (resp. ends) at $i$ (ignoring all $0$ entries).

Conversely, if either $(+)_i$ or $(-)_i$ holds, then $i$ is proper in $(B,\prec)$.
\end{proposition}

\begin{definition}
\label{def:proper mutation}
Suppose index~$i$ is proper in the linearly ordered matrix $(B, \prec)$. 
Suppose that condition $(+)_i$ (resp. $(-)_i$) from Proposition~\ref{prop:block proper char} holds with index~$j$.
We define a new linearly ordered matrix $\mu^+_i(B) = (B', \prec')$ (resp. $\mu^-_i(B)$) by setting $B' = \mu_i(B)$ and 
creating a new linear order $\prec'$ by increasing (resp. decreasing) the position of $i$ in the ordering past index $j$, leaving the relative positions of all other indices fixed.

The linearly ordered matrix $\mu^+_i(B, \prec)$ (resp. $\mu^-_i(B, \prec)$) is well defined up to wiggle equivalence. 
When both are defined, the two linearly ordered matrices $\mu^+_i(B, \prec)$ and $\mu^-_i(B, \prec)$ are equivalent up to wiggles and cyclic shifts (see Example~\ref{eg:small B LOM}).
We introduced two notions of proper mutation $\mu^\pm_i$ (rather than the single notion in \cite{FN}) because we would like to keep careful track of when we use cyclic shifts.

The set of linearly ordered matrices which can be obtained by a sequence of proper mutations, wiggles, and cyclic shifts is called a \emph{proper mutation class}.

A sequence of mutations of a linearly ordered matrix is \emph{linearly proper} if there exists a sequence proper mutations (performed at the same indices in the same order) and wiggles which result in a linearly proper matrix.
\end{definition}

\begin{proposition}[{\cite[Proposition~6.4]{FN}}]
Proper mutation is well defined up to wiggles and cyclic shifts.
\end{proposition}

Thus when considering linearly ordered matrices up to wiggle equivalence and cyclic shifts, we may omit the choice of sign $\pm$ and simply write $\mu_i(B, \prec)$ for a proper mutation.

\begin{example}
\label{eg:small B LOM}
Let $B, B'$ be as in Example~\ref{eg:small B}.
Every index in the linearly ordered matrix $(B, 1\prec2\prec3)$ is proper. 
Because both conditions $(+)_2$ and $(-)_2$ from Proposition~\ref{prop:block proper char} hold, we can compute the proper mutations:
$$\mu^+_2(B, 1\prec2\prec3) = (\mu_2(B), 1\prec3\prec2),$$ 
$$\mu^-_2(B,1\prec2\prec3) = (\mu_2(B), 2\prec1\prec3).$$
These two linearly ordered matrices are cyclic shifts of each other. 
In both of these linearly ordered matrices, we have condition $(-)_3$. 
However, $(+)_3$ holds only in $\mu_2^+(B, 1\prec 2\prec 3) = (\mu_2(B), 1\prec3\prec2)$. 
So we can compute:
$$\mu_3^- \circ \mu_2^-(B,1\prec2\prec3) = (B', 3\prec1\prec2),$$ 
$$\mu_3^+ \circ \mu_2^-(B,1\prec2\prec3) = (B', 1\prec2\prec3),$$ 
$$\mu_3^- \circ \mu^+_2(B,1\prec2\prec3) = (B', 2\prec3\prec1),$$ 
all of which are proper-mutation equivalent to $(B, 1\prec2\prec3)$, and are cyclic shifts of each other. 
\end{example}


\begin{definition}
\label{def: totally proper}
A skew-symmetrizable matrix is \emph{totally proper} if it has a linear ordering so that its associated proper mutation class contains only proper matrices (and thus includes its mutation class).
\end{definition}

In other words, a matrix is totally proper if there is a linear order on its rows/columns such that, given any sequence of mutations, it is possible to realize them as a sequence of  proper mutations, where, if needed, we are allowed to apply wiggles and cyclic shifts between successive proper mutations.

Our main result shows something stronger; that we do not need cyclic shifts.

\begin{definition}
\label{def: totally linearly proper}
A skew-symmetrizable matrix is \emph{totally linearly proper} if it has a linear ordering so that every sequence of mutations is linearly proper.
\end{definition}

Note that totally linearly proper requires only that there exists \emph{some} sequence of proper mutations and wiggles that lifts a particular mutation sequence. 
It is possible that $\mu_i^\pm$ are both applicable to a linearly ordered matrix, but only one of them results in a linearly proper matrix.

Here we give a few small examples.

\begin{example}
\label{eg:2 vertex totally proper}
Consider the skew symmetrizable matrices:
$$
C(a,b) = \begin{pmatrix}
0 & a \\
-b & 0
\end{pmatrix},
$$
where $a,b$ are coprime positive integers.
Each matrix $C(a,b)$ is linearly proper with ordering $1\prec2$, and (either) proper mutation gives:
$$\mu_1(C(a,b)) = \mu_2(C(a,b)) = \begin{pmatrix}
0 & -a \\
b & 0
\end{pmatrix},$$
which is isomorphic to $C(b,a)$ (after relabeling $1$ and $2$).
Indeed, both $\mu^+_1(C(a,b), 1\prec2)$ and $\mu^-_2(C(a,b),1\prec2)$ have linear order $2\prec1$. 
Thus $\mu^+_1(C(a,b), 1\prec2) = \mu^-_2(C(a,b),1\prec2)$ is isomorphic to $C(b,a)$, and so each $C(a,b)$ is totally proper (indeed, totally linearly proper).

Subtly different, both $\mu^-_1(C(a,b))$ and $\mu^+_2(C(a,b))$ have linear order $1\prec2$. 
Each index remains proper, but now both $(+)_1$ and $(-)_2$ fail to hold, and so we can only continue to perform $\mu^-_1$ and $\mu^+_2$ to this linearly ordered matrix. 
In all cases, the result is uniquely defined up to cyclic shifts.

We note that $C(1,1), C(1,2),$ and $C(1,3)$ are the finite-type quivers $A_2, B_2,$ and $G_2$ respectively.
\end{example}

\begin{example}
\label{eg:Rescaled markov}
Consider the skew-symmetrizable matrix 
$$ B = \begin{pmatrix}
0 & 1 & -2 \\ 
-4 & 0 & 4 \\
2 & -1 & 0
\end{pmatrix},$$
which has skew-symmetrizing matrix $\texttt{diag}(4,1,4)$.
This has a finite mutation class (every mutation results in $-B$), and is totally linearly proper with any cyclic shift of the order $1\prec2\prec3$. 
\end{example}

\begin{example}
We give two instructive examples related to linearly proper and linearly totally proper matrices. 
The matrix
$$ A_3 = \begin{pmatrix}
0 & 1 & 0 \\ 
-1 & 0 & 1 \\
0 & -1 & 0
\end{pmatrix},$$
is totally linearly proper with order $1 \prec 2 \prec 3$, however the linearly ordered matrix $A' = \mu_3^+\circ \mu_1^-(A_3) = (-A_3, 1 \prec2\prec3)$ is proper but not linearly proper. 
In order to perform either $\mu_2^{\pm}$ to $A'$ we must first wiggle $1$ and $3$.
We can instead perform the mutation sequence $\mu_2 \circ \mu_3 \circ \mu_1(A_3)$ as the proper mutations $\mu_2^+ \circ \mu_3^- \circ \mu_1^+(A_3)$, which results in a linearly proper matrix with order $3 \prec 1 \prec 2$. 
As a consequence, $A'$ with the order $1 \prec 2 \prec 3$ is not totally linearly proper, despite being the result of applying only proper mutations to $A_3$.
\end{example}

Thus totally linearly proper is a much stronger condition than totally proper.

\begin{proposition}
If $B$ is totally linearly proper then $B$ is totally proper.
\end{proposition}

The following fundamental results on totally proper matrices generalize (with the same proofs) to the skew-symmetrizable setting.

\begin{proposition}[{\cite[Remarks~11.2,14.5]{FN}}]
\label{prop:totally proper hereditary}
Being proper or totally proper is a hereditary property.
That is, if $(B, \prec)$ is (totally) proper then so is every restriction of $(B, \prec)$ to any subset of the indices.
\end{proposition}

\begin{theorem}[{\cite[Theorems~2.16 and~14.3]{FN}}]
\label{thm:totally proper unique}
There is at most one (up to wiggles) totally proper cyclic ordering for a given skew-symmetrizable matrix.
A candidate cyclic ordering can be computed from a linear program associated to the simple directed graph $K(B)$.
\end{theorem}

These imply similar results for linearly proper matrices.

\begin{proposition}
\label{prop:linear proper hereditary}
Being linearly proper or totally linearly proper is a hereditary property.
\end{proposition}

\begin{remark}
 The analogue of Theorem \ref{thm:totally proper unique} does not hold for linearly proper matrices, that is to say, there can be different non wiggle-equivalent totally linearly proper orders for a given skew-symmetrizable matrix. See Example~\ref{eg:Rescaled markov}.
Note that all totally lineary proper linear orderings lie within the unique wiggle-equivalence class of the totally proper cyclic ordering.
\end{remark}

\subsection{Roots and bilinear lattices}
\label{subsec:bilinear lattices}

An axiomatic treatment of bilinear lattices appears in \cite[Section 2]{HK}.
We restate several of their notions including a particular braid group action.

\begin{definition}
\label{def:bilinear lattice}
A \emph{bilinear lattice} is a (finite rank, torsion-free) abelian group $\Gamma$ equipped with a non-degenerate bilinear form $\langle \cdot, \cdot \rangle : \Gamma \times \Gamma \rightarrow \mathbb Z$.   
We use $\lsym \cdot, \cdot \rsym$ to denote the corresponding symmetrized bilinear form $\lsym a,b\rsym = \langle a, b \rangle + \langle b, a \rangle$.
\end{definition}

\begin{definition}
\label{def:roots}
A \emph{root} $\alpha$ is an element of $\Gamma$ such that $\langle \alpha, \alpha \rangle > 0$ and both the ratios $\frac{\langle \alpha, x \rangle}{\langle \alpha, \alpha \rangle}, \frac{\langle x, \alpha \rangle}{\langle \alpha, \alpha \rangle}$ lie in $\mathbb Z$ for all $x \in \Gamma$.
Each root $\alpha$ has a corresponding reflection action on $\Gamma$, $s_\alpha$, defined by:
$$s_\alpha(x)=x-\frac{2\lsym \alpha,x\rsym}{\lsym \alpha, \alpha\rsym}\alpha.$$
\end{definition}

We now introduce the notion of exceptional sequences in bilinear lattices.

\begin{definition}
\label{def:exceptional for lattices}
A sequence of roots $V=(v_1, v_2, \ldots, v_r)$ is an \emph{exceptional sequence of roots} if $\langle v_i, v_j \rangle = 0$ whenever $i > j$.
\end{definition}

\begin{lemma}\label{lem:max-len}  The length of an exceptional sequence in $\Gamma$ is at most the rank of~$\Gamma$.\end{lemma}
\begin{proof} Suppose that $(v_1,\dots,v_r)$ is an exceptional sequence, and let
$$a_{1}v_{i_1}+\dots a_{p}v_{i_p}=0,$$ with $i_1<i_2<\dots<i_p$ and all the $a_i$ non-zero. Now apply $\langle\cdot,v_{i_1}\rangle$ to $a_{1}v_{i_1}+\dots a_{p}v_{i_p}$. We get $a_1\langle v_{i_1},v_{i_1}\rangle$, which must be nonzero, thus yielding a contradiction. \end{proof}

Consequently, we make the following definition:

\begin{definition} An exceptional sequence in $\Gamma$, a free abelian group of rank $n$, is called \emph{complete} if it contains $n$ terms. \end{definition}

\begin{definition}
\label{def:artin braid group}
The \emph{(Artin) braid group} $\mathbf B_r$ on $r$ strands is the group generated by $\sigma_1,\dots,\sigma_{r-1}$ with relations $\sigma_i \sigma_j = \sigma_j \sigma_i$ if $|i-j| > 2$ and $\sigma_i \sigma_{i+1} \sigma_i = \sigma_{i+1} \sigma_i \sigma_{i+1}$.
We think of $\sigma_i$ as a crossing of the $i$-th strand over the $i+1$-st strand. (Note that the braid group generators $\sigma_i$ are denoted $\mu_i^{-1}$ in \cite{ST}.)
The \emph{signed braid group} is the wreath product $\mathbf B_r \ltimes \mathbb (\mathbb Z/2\mathbb Z)^r$.
It has additional generators $\rho_1, \ldots, \rho_r$ and relations $\rho_i^2=1, \rho_{i+1} \sigma_i = \sigma_i \rho_i, \rho_{i} \sigma_i = \sigma_i \rho_{i+1}$ and $\rho_i \sigma_j = \sigma_j \rho_i$ for $|i-j|>2$. We think of $\rho_i$ as adding one in the $i$-th copy of $\mathbb Z/2\mathbb Z$.
\end{definition}

\begin{proposition}[{\cite[Proposition 2.6]{HK}}]
\label{prop:braid action}
Let $(v_1,v_2,\cdots,v_r)$ be an exceptional sequence of roots.
There is a signed braid group action on exceptional sequences as follows:
\begin{align*}
\sigma_i(v_1, v_2, \cdots, v_r) & := (v_1, \cdots, v_{i-1}, s_{v_i}(v_{i+1}), v_i, v_{i+2}, \cdots, v_r)\\
\sigma_i^{-1}(v_1, v_2, \cdots, v_r) & := (v_1, \cdots, v_{i-1}, v_{i+1}, s_{v_{i+1}}(v_i), v_{i+2}, \cdots, v_r)\\
\rho_i(v_1, v_2, \cdots, v_r) & := (v_1, \cdots, v_{i-1}, - v_i, v_{i+1}, \cdots, v_r).\\
\end{align*}
In other words, $\sigma^{\pm 1}_i$ swaps the $i$ and $i+1$st elements of the exceptional sequence, and replaces one of them by a reflection over the other.
The sign operators $\rho_i$ negate the indicated entry.
\end{proposition}

\section{Proper mutations and the signed braid group}
\label{sec:braid orbit}

The goal of this section is to construct an analog to the unipotent companion from \cite{FN} for the skew-symmetrizable setting, and
prove Corollary~\ref{cor:proper mutation class is braid orbit exceptional}, which states that proper mutations of linearly ordered matrices correspond to signed braid group operations on exceptional sequences.

\begin{definition}
\label{def:initial exceptional sequence}
To each linearly ordered initial seed $(B, \prec)$, we associate a corresponding bilinear lattice and exceptional sequence. 
We use $\Gamma = \mathbb Z^n$, with bilinear form 
\[ 
\langle e_i, e_j \rangle = \begin{cases} 0 & \text{if } j \prec i, \\ d_{i} & \text{if } i = j, \\ -d_i b_{ij} & \text{if } i \prec j.\end{cases} 
\]
The corresponding exceptional sequence is $V_{(B, \prec)} = (\{e_1, \ldots, e_n\}, \prec)$ (with $e_i \prec e_j$ whenever $i \prec j$). 
\end{definition}

\begin{definition}
\label{def:companion of exceptional sequence}
To each exceptional sequence $V = (v_1, \dots, v_n)$ there is an associated $n \times n$ \emph{upper triangular companion matrix} $U_V = (u_{ij})$ with $u_{ij} = \langle v_i, v_j \rangle$.
\end{definition}

\begin{definition}
\label{def:companion}
For every linearly ordered quiver $(B, \prec)$ we have a bilinear lattice $\Gamma_{(B, \prec)}$ and a complete exceptional sequence of roots $V_{(B, \prec)}$.
From the exceptional sequence we can construct an upper triangular companion matrix $U_{(B,\prec)} = U_{V_{(B,\prec)}}$.
If there is no risk of ambiguity, we may omit the linear order $\prec$ from the notation and simply write $\Gamma_B$ and $U_B$.
\end{definition}

\begin{example}
\label{eg:bilinear order skew symm}
Consider the matrices $B, B'$ from Example~\ref{eg:small B}.  
We construct the upper triangular companion $U_B$ from $(B, 1\!\prec\!2\!\prec\!3)$ as described in Definition~\ref{def:companion}:
$$U_B = \begin{pmatrix} 2 & -2 & -4 \\ 0 & 1 & -8 \\ 0 & 0 & 4  \end{pmatrix}.$$
The upper triangular companion $U_{B'}$ of $(B', 1\!\prec\!2\!\prec\!3) (= \mu^+_3 \circ \mu^+_2(B, 1\prec2\prec3))$ is:
$$U_{B'}= \begin{pmatrix}
2 & -38 & 20 \\
0 & 1 & -8 \\
0 & 0 & 4
\end{pmatrix}.$$
\end{example}

An equivalent, and often useful, definition of the \emph{upper triangular companion} matrix follows:

\begin{proposition}
\label{prop:def U}
Let $B$ be a skew-symmetrizable matrix, written with the rows and columns ordered by $\prec$, and with skew-symmetrizing matrix $D$.  
The upper triangular companion matrix $U_B$ is the unique upper triangular matrix with diagonal~$D$ satisfying
$$DB = U_B^T - U_B.$$
\end{proposition}

Compare with the definition of the unipotent companion in \cite[Definition 4.2]{FN}.

\begin{definition}
\label{def:invariant congruence}
The \emph{integral congruence} class of a matrix $U$ is the set of matrices $\{ M U M^T | M \in GL_n(\mathbb{Z})\}$.
If two matrices lie in the same integral congruence class, we say they are \emph{integrally congruent}.
\end{definition}

\begin{remark}
  \label{rem:braid congruence}
In Proposition~\ref{prop:braid action} we defined a signed braid group action on exceptional sequences of roots $V$.
Thus we have a signed braid group action on the associated upper triangular companion matrix defined by $\sigma U_V = U_{\sigma V}$.

Further, the braid group action restricts to the integral upper triangular matrices $U$ satisfying $u_{ii}|u_{ij}$ and $u_{jj}|u_{ij}$ for all $i,j$.
In the case where $U$ is unipotent, the braid group action restricts to the one studied in \cite{Bondal}.
\end{remark}

\begin{remark}
As the signed braid group acts by a linear map on the entries of an exceptional sequence, we see that the signed braid group acts on $U_V$ by congruence.
But note that the action of $\sigma_i$ (and in particular, the reflection $s_{v_{i+1}}$) depends on the particular exceptional sequence, and so this braid group action is generally not a linear action. 
See the following example.
\end{remark}

\begin{example}
\label{eg:congruence action braid group}
Consider an exceptional sequence $V = v_1 \prec v_2$ with corresponding upper triangular companion 
\[ \begin{pmatrix}
u_{11} & u_{12} \\ 0 & u_{22}
\end{pmatrix}.  \]

Then the upper triangular companion of $\sigma_1(V)$ is:
\[
\begin{pmatrix}
-\frac{u_{12}}{u_{11}} & 1 \\ 1 & 0
\end{pmatrix}
\begin{pmatrix}
u_{11} & u_{12} \\ 0 & u_{22}
\end{pmatrix} 
\begin{pmatrix}
-\frac{u_{12}}{u_{11}} & 1 \\ 1 & 0
\end{pmatrix}= 
\begin{pmatrix}
u_{22} & -u_{12} \\ 0 & u_{11}
\end{pmatrix}
\]
\end{example}

As in \cite{FN}, proper mutations correspond to signed braid group operations.

\begin{example}
\label{eg:braiding seqs of roots}
Continuing from Example~\ref{eg:bilinear order skew symm}, we first compute $\sigma_2 \circ \sigma_2(V_B)$:
\begin{align*}
\sigma_2 \circ \sigma_2 (e_1, e_2, e_3) &= \sigma_2 (e_1, s_{e_2}(e_3), e_2) \\
&= \sigma_2 (e_1, 8 e_2 + e_3, e_2) \\
&= (e_1, -15 e_2 - 2 e_3, 8 e_2 + e_3),
\end{align*}
corresponding to the linear transformation 
$$G = \begin{pmatrix}
1 & 0 & 0 \\
0 & -15 & -2 \\
0 & 8 & 1
\end{pmatrix}.$$
The associated upper triangular companion is 
$$G U G^T = \begin{pmatrix}
2 & 38 & -20 \\
0 & 1 & -8 \\
0 & 0 & 4
\end{pmatrix}.$$
This is almost $U_{B'}$, except that the signs in the first row are incorrect.
We can change them by applying the reflection $\rho_1$. So $U_{B'}$ is the upper triangular companion to $V' = (-e_1, -15 e_2 - 2 e_3, 8 e_2 + e_3)$ in $\Gamma_B$.

We have found a sequence of signed braid group operations that transforms $V_B$ into an exceptional sequence whose pairings match those of $V_{B'}$ in $\Gamma_{B'}$.
The linear map from $\Gamma_{B} \rightarrow \Gamma_{B'}$ sending $V' \mapsto V_{B'}$ is an isomorphism.
This implies that both $U_B$ and $U_{B'}$ are integrally congruent. 
\end{example}

In this section we will show that Examples~\ref{eg:bilinear order skew symm} and~\ref{eg:braiding seqs of roots} illustrate a general phenomenon; 
that the upper triangular companions associated to proper-mutation-equivalent skew-symmetrizable matrices are within the same braid group orbit.
Theorem~\ref{thm:proper mutation class is in braid orbit} generalizes \cite[Theorem~19.1]{FN}. 

To do so, we will need the following observation describing how runs of $\sigma_i$ act on exceptional sequences and thus the upper triangular companion.

\begin{lemma}
\label{lem:run of sigmas ExceptionalSeq}
Let $V = (v_1 \prec v_2 \prec \ldots \prec v_n)$ be an exceptional sequence and fix $k \leq j$.
Then $\sigma_{j-1} \circ \sigma_{j-2} \circ \cdots \circ \sigma_k (V)$ is the exceptional sequence 
$$(v_1 \prec v_2 \prec \ldots v_{k-1} \prec v'_{k+1} \prec v'_{k+2} \prec \ldots  \prec v'_j \prec v_k \prec v_{j+1} \prec \ldots \prec v_n),$$
where $v_i' = v_i + (-b_{ki}) v_k$, with $-b_{ki} = 2\lsym v_k,v_i\rsym / \lsym v_i,v_i\rsym$.
\end{lemma}

\begin{proof}
The proof follows by induction and Definition~\ref{def:roots}.
We braid $v_k$ over each of $v_{k+1}, \ldots, v_{j}$, which leaves the vector $v_k$ fixed and changes each of these intermediate vectors by reflecting them over $v_k$.
\end{proof}

The following is immediate from Definition~\ref{def:companion of exceptional sequence}.

\begin{proposition}
\label{prop:cvectors make U}
Let $V = (v_1 \prec \cdots \prec v_n)$ be an exceptional sequence in a bilinear lattice $\Gamma$, with bilinear form $\langle e_i, e_j \rangle = e_i U e_j$ for some matrix $U$. Write the roots in $V$ in the basis $e_1, \ldots, e_n$, and place the  coordinates of $v_i$ in the columns of a matrix $C$. 
Then $U_V = C^T U C$.
\end{proposition}

Lemma~\ref{lem:run of sigmas ExceptionalSeq} and Proposition~\ref{prop:cvectors make U} imply the following lemma.

\begin{lemma}
\label{lem:run of sigmas U}
Let $U_{B}$ be an upper triangular companion of an $n \times n$ linearly ordered matrix $(B, \prec)$.
Then $$\sigma_{j-1} \circ \sigma_{j-2} \circ \cdots \circ \sigma_k(U_{B}) = \pi_{k,j} (I + F(k,j))^T U_{B} (I + F(k,j)) \pi_{k,j}^{T},$$
where $\pi_{k,j}$ is the permutation matrix of the $(j-k)$-cycle permutation 
$$(1,2,\ldots,k-1,k+1, k+2,\ldots,j,k,j+1,\ldots,n),$$ 
$I$ is the $n \times n$ identity matrix, and 
$F(k,j)$ is the matrix which is $0$ except on the $k$th row, where 
$$F(k,j)_{ki} = \begin{cases} -b_{ki} & \text{ if } k \prec i \preceq j, \\ 0 & \text{ else.} \end{cases}$$
\end{lemma}

\begin{example}
\label{eg:run of sigmas}
Let $B$ be the linearly ordered matrix in Example~\ref{eg:small B LOM}, and $U_B$ its upper triangular companion (shown in Example~\ref{eg:bilinear order skew symm}).
The braid group operator $\sigma_1$ acts on $U_B$ by congruence with the matrix 
$$ \begin{pmatrix}
1 & 1 & 0 \\
1 & 0 & 0 \\
0 & 0 & 1
\end{pmatrix} = 
\begin{pmatrix}
0 & 1 & 0 \\
1 & 0 & 0 \\
0 & 0 & 1
\end{pmatrix}
\begin{pmatrix}
1 & 0 & 0 \\
1 & 1 & 0 \\
0 & 0 & 1
\end{pmatrix},$$
(c.f.\ Example~\ref{eg:congruence action braid group},) in agreement with $\pi_{12} (I + F(1,2))^T$ from Lemma~\ref{lem:run of sigmas U}.
The resulting upper triangular matrix is 
$$ \begin{pmatrix} 
1 & 2 & -12 \\ 
0 & 2 & -4 \\ 
0 & 0 & 4
\end{pmatrix},$$
which $\sigma_2$ acts on by congruence with the matrix 
$$\begin{pmatrix}
1 & 0 & 0 \\
0 & 2 & 1 \\
0 & 1 & 0
\end{pmatrix}.
$$ 
Composing these two congruences, we see that $\sigma_2 \circ \sigma_1$ acts on $U_B$ by congruence with the matrix
$$
\begin{pmatrix}
1 & 0 & 0 \\
0 & 2 & 1 \\
0 & 1 & 0
\end{pmatrix} \begin{pmatrix}
1 & 1 & 0 \\
1 & 0 & 0 \\
0 & 0 & 1
\end{pmatrix} = 
\begin{pmatrix}
1 & 1 & 0 \\
2 & 0 & 1 \\
1 & 0 & 0
\end{pmatrix} 
= \begin{pmatrix}
0 & 1 & 0 \\
0 & 0 & 1 \\
1 & 0 & 0
\end{pmatrix}
\begin{pmatrix}
1 & 0 & 0 \\
1 & 1 & 0 \\
2 & 0 & 1
\end{pmatrix}. 
$$
Which matches $\pi_{13} (I + F(1,3))^T$. 
\end{example}

\begin{example}
Continuing from Example~\ref{eg:run of sigmas},
if we apply $\sigma_2 \circ \sigma_1$ to $U_B$, we find something surprising:
$$
\begin{pmatrix}
1 & -8 & 2 \\
0 & 4 & 4 \\
0 & 0 & 2
\end{pmatrix}.
$$
The entries of $\sigma_2 \circ \sigma_1(U_B)$ are a signed permutation of those in $U_B$. 
If we iterate this map a few more times, we find that $(\sigma_2 \circ \sigma_1)^3(U_B) = U_B$.
\end{example}

The signed braid group action has a nontrivial kernel.
(This proposition can be recovered by using \cite[Proposition~2.5]{HK} twice.)

\begin{proposition}
\label{prop:cyclic shifts}
We have 
$$\sigma_{n-1} \sigma_{n-2} \cdots \sigma_1(U_B) = U_{c(B)},$$
where $c$ is the permutation $(2,\ldots,n,1)$. 
Thus $(\sigma_{n-1} \sigma_{n-2} \cdots \sigma_1)^n$ fixes every invertible upper triangular matrix.
We call $U_{c(B)}$ a \emph{cyclic shift} of $U_{B}$.
\end{proposition}

\begin{proof}
By Lemma~\ref{lem:run of sigmas U}, the product $\sigma_{n-1} \sigma_{n-2} \cdots \sigma_1$ acts on $U$ by congruence with the following matrix $G$:
\begin{equation}
\label{eq:G rotation} 
\begin{pmatrix}
b_{12} & 1 & 0 & \cdots & 0\\
b_{13} & 0 & 1 & \cdots & 0\\
\vdots &  & & \ddots  &  \vdots \\
b_{1n} & 0 & \cdots & 0 & 1 \\
1 & 0 & \cdots & 0 & 0 
\end{pmatrix}.
\end{equation}
(This is extremely similar to the matrix $G$ described in \cite[Proposition~4.4]{FN}; we follow essentially the same proof.)
Let $B_1$ be the $n \times n$ matrix which has the same first row as $B$, and is $0$ otherwise. 
Thus $G = c(I + B_1)^T$, where we use $c$ for its permutation matrix.
As $D - U$ is strictly upper triangular, $(D-U)B_1 = 0$ or equivalently $DB_1 = UB_1$.
Because the top row of $D - U - DB_1$ is $0$, we have $B_1^T(D - U - DB_1)=0$ or equivalently $B_1^T D = B_1^T U + B_1^T D B_1 =B_1^T U + B_1^T U B_1 $.
We compute 
$$G U G^T = c( U + U B_1 + B_1^T U + B_1^T U B_1)c^T = c(U+ D B_1 + B_1^T D )c^T,$$
which is exactly $U_{c(B)}$.
\end{proof}

\begin{proposition}
\label{prop:wiggles braid group}
Let $(B,\prec) = (B, i_1 \prec i_2 \prec \ldots \prec i_n)$ be a linearly ordered matrix.
Let $(B,\prec')$ be a wiggle of $(B, \prec)$. 
Then $U_{(B,\prec')} = \sigma_k(U_{(B,\prec)})$, where the wiggled indices are $i_k, i_{k+1}$. 
\end{proposition}

\begin{proof}
We can only wiggle $i_k, i_{k+1}$ if $b_{i_k i_{k+1}}=0$.
If $b_{i_k i_{k+1}}=0$ then, by Lemma~\ref{lem:run of sigmas U},  $\sigma_k$ acts on $U_{(B, \prec)}$ by conjugation with the transposition matrix $\pi_{k,k+1} = (k, k+1)$.
This gives exactly $U_{(B, \prec')}$.
\end{proof}

\begin{theorem}
\label{thm:proper mutation braid group}
Let $(B, i_1 \prec i_2 \prec \cdots \prec i_n)$ be a linearly ordered matrix with $i_k$ proper.
Let $i_j$ be the corresponding index given by Proposition~\ref{prop:block proper char}.

\noindent
If $(+)_{i_k}: i_k \preceq i_j$, then 
$$U_{\mu^+_{i_k}(B)} = \rho_j \sigma_{j-1} \cdots \sigma_k(U_{B}).$$
If $(-)_{i_k}: i_j \preceq i_k$, then 
$$U_{\mu^-_{i_k}(B)} = \rho_j \sigma^{-1}_{j} \cdots \sigma^{-1}_{k-1}(U_{B}).$$
\end{theorem}

\begin{proof}
Suppose we have $i_k \preceq i_j$ and we are interested in $\mu^+_{i_k}(B)$. 
Let $D$ be the skew-symmetrizing matrix of $B$.
By Proposition~\ref{prop:def U} we have $DB = U^T - U$ (up to reordering the rows and columns).
Let $U' = \rho_j \sigma_{j-1} \cdots \sigma_k(U_{B})$. 
Then $U'$ is necessarily upper triangular, with $D$ on the diagonal 
(ordered according to $\prec'$, recall that $\sigma_i$ acts on the diagonal entries as the transposition $(i,i+1)$ and $\rho_i$ leaves the diagonal fixed).
So, by Proposition~\ref{prop:def U}, we only need to show that $D\mu_i(B) = U'^T - U'$ (up to reordering the rows and columns).

Recall \cite[Lemma~3.2]{BFZ} that skew-symmetrizable matrix mutation can be computed as the matrix product $\mu_i(B) = (J + E) B (J + F)$ with the entries of $E,F,J$ all $0$ except for: $E_{ik} = \max(0, -b_{ik}),$ $F_{ki} = \max(0, b_{ki})$, and 
$$J_{ii} = \begin{cases} -1 & \text{if } i=k, \\ 1 & \text{else.}\end{cases}$$
Therefore we wish to show (up to permuting rows and columns) that:
$$ D (J + E) B (J + F) = U'^T - U'.$$
We can rewrite the left-hand side via:
$$ D (J + E) B (J + F) = D (J + E) D^{-1} D B (J + F) = D (J + E) D^{-1} (U^T - U) (J + F).$$
Note that $D (J + E) = (J + F)^T D$, so it suffices to show (up to permuting rows and columns) that 
$$ (J+F)^T (U^T - U) (J + F) = U'^T - U'$$
or 
$$ (J+F)^T U (J + F) = U'.$$ 
By definition of $F$ and our choice of $i_j$, this is exactly Lemma~\ref{lem:run of sigmas U}.

The other case ($(-)_{i_k}: i_j \preceq i_k$) is similar, we omit it.
\end{proof}

If $U_V$ is the unipotent companion of an exceptional sequence $V$, then Theorem~\ref{thm:proper mutation braid group} shows, for example, that $\mu_i^+(U_v) = U_{\Sigma^{\pm 1} \sigma_{j-1} \sigma_{j-2} \cdots \sigma_i(V)}$.

Summarizing Propositions~\ref{prop:cyclic shifts} and~\ref{prop:wiggles braid group} and Theorem~\ref{thm:proper mutation braid group}, we have the following theorem.

\begin{theorem}
\label{thm:proper mutation class is in braid orbit}
The signed braid group orbit of an upper triangular companion of a linearly ordered matrix is preserved under: cyclic shifts, wiggles, and proper mutations.
\end{theorem}

By definition, for any element $\sigma$ in the signed braid group we have $\sigma U_V = U_{\sigma V}$.
Thus we have the following corollary:

\begin{corollary}
\label{cor:proper mutation class is braid orbit exceptional}
The signed braid group orbit of the exceptional sequence $V_B$ in $\Gamma_B$ (considered up to isometry) is preserved under cyclic shifts, wiggles, and proper mutations.
\end{corollary}

\section{Invariants of proper mutations}
\label{sec:invariants}

The signed braid group orbit of an upper triangular companion is a powerful mutation invariant (Theorem~\ref{thm:proper mutation class is in braid orbit}), but it is difficult to use.
We do not know of any algorithms or canonical representatives of the signed braid group orbit of an upper triangular matrix.
So we briefly remind the reader of some associated weaker (but easier to compute) invariants discussed in \cite{FN} and compute new examples. 

\begin{proposition}
Let $B$ be a linearly ordered matrix and $U_B$ its upper triangular companion.
Then the integral congruence class of $U_B$ contains the braid group orbit of $U_B$.
Thus the integral congruence class is a proper mutation invariant.
\end{proposition}

The integral congruence class remains difficult to work with. 

\begin{definition}
\label{def:invariant similarity}
The \emph{integral similarity} class of a matrix $C$ is the set of matrices $\{ M C M^{-1} | M \in GL_n(\mathbb{Z})\}$.
If two matrices lie in the same integral similarity class, we say they are \emph{integrally similar}.
\end{definition}

\begin{definition}
\label{def:cosquare}
The \emph{cosquare} of an invertible matrix $U$ is the matrix $C_U = U^{-T}U$ (where $U^{-T}$ denotes the inverse transpose of $U$). 
If $U^{-1}$ is not an integer matrix, then the cosquare may not be either. However, if $U$ is integral then $C_U$ is rational. 
\end{definition}

\begin{proposition}
\label{prop:cosquare similarity}
If $U, U'$ are integrally congruent, then $C_U, C_{U'}$ are integrally similar.
\end{proposition}

\begin{remark}
Congruence of a matrix and similarity of its cosquare over $\mathbb{C}$ (instead of $\mathbb{Z}$) are equivalent \cite{HS}.
However the converse of Proposition~\ref{prop:cosquare similarity} is false. 
The two $2\times 2$ matrices $I$ and $-I$ have identical cosquares, yet they are not integrally congruent.
\end{remark}

\begin{example}
\label{eg:rank 2 cosquares}
Consider the upper triangular matrices
$$ U_m = \begin{pmatrix}
1 & -m \\
0 & m \\
\end{pmatrix}$$
parameterized by an integer $m$. 
We compute their cosquares:
$$ C_m = U_m^{-T} U_m 
= \begin{pmatrix} 
1 & -m \\ 
1 & -m+1
\end{pmatrix}.$$
\end{example}

\begin{remark}
Integral similarity can be effectively computed, though we have no canonical representative for the integral similarity class. 
Software to compute integral similarity appears in \cite{EHO} (in \texttt{Hecke}) and \cite{BHJ} (in \texttt{Magma}).
\end{remark}

Integral similarity classes themselves have much more accessible invariants. 
We will repeatedly use the following.

\begin{definition}
\label{def:Alexander poly}
The Alexander polynomial of a matrix $U$ is the characteristic polynomial of its cosquare: 
$\Delta_U(t) = \det(tI - C_U)$. 
\end{definition}

\begin{remark}
By the construction of $U$, we have $\det(U)=\det(D)$.
In general, $\Delta_U(t) \det(U) = \det(tU - U^T).$
Note that $\Delta_U(t)$ does not determine $\det(D)$, so $\det(tU - U^T)$ is a stronger invariant. 
\end{remark}

\begin{proposition}
\label{prop:Alexander invariant}
If $C_U$ and $C_{U'}$ are (integrally) similar, then $\Delta_U(t) = \Delta_{U'}(t)$.
Thus $\Delta_U(t)$ is a proper mutation class invariant.
\end{proposition}

\begin{example}
Continuing Example~\ref{eg:rank 2 cosquares}, the Alexander polynomial of $U_m$ is:
$$ \det(tI - C_m) = (t-1) (t+m-1) +m = t^2 +(m-2)t +1.$$

Because the characteristic polynomials are all distinct, we conclude that the matrices $U_m$ (resp. $C_m$) each lie in distinct integral congruence (resp. similarity) classes.
\end{example}

\begin{example}
More generally, recall the $2\times 2$ skew-symmetrizable matrices $C(a,b)$ defined in Example~\ref{eg:2 vertex totally proper}.
They have Alexander polynomials 
$$\Delta_{C(a,b)}(t) = \det(tI - C_U) = (t-1)^2 + ab t.$$
\end{example}

\begin{example}
Recall the linearly ordered matrix $B$ from Example~\ref{eg:Rescaled markov}.
Its Alexander polynomial is $\Delta_{B}(t) = \det(tI - C_U) = (t-1)^3 + 4 t (t-1).$
\end{example}

\begin{example}
\label{eg:3 vertex markov invariant}
Consider an arbitrary skew-symmetrizable $3 \times 3$ matrix:
$$ B = \begin{pmatrix}
0 & x & -y \\
-x' & 0 & z \\
y' & -z' & 0
\end{pmatrix},$$
with $x,z \geq 0$. Let $D = \operatorname{diag}(d_1, d_2, d_3)$ be the skew-symmetrizer. 
The upper triangular companion is then
$$ U_B = \begin{pmatrix}
d_1 & -d_1x & d_1y \\
0 & d_2 & -d_2z \\
0 & 0 & d_3
\end{pmatrix}.$$

R.~Akagi showed that the Markov constant (whose definition is attributed to Tomoki Nakanishi) $M(B) = x x' + y y' + z z' - xy'z = x x' + y y' + z z' - x'yz'$ is a mutation invariant~\cite{ASM3}. 
(An extremely similar construction, using \emph{quasi-Cartan companions}, also appears in \cite{SSM3}. 
In the skew-symmetric case, the Markov constant agrees with the Markov constant introduced in~\cite{BBH}.)
This constant also appears in the coefficients of $\Delta(t)$:
$$ \Delta(t) = t^3 + ( x x' + y y' + z z' - xy'z - 3) t^2 - ( x x' + y y' + z z' - xy'z - 3) t - 1.$$
\end{example}

\newcommand\dd{d}
\begin{example}
Consider an acyclic skew-symmetrizable $4 \times 4$ matrix:
$$ B = \begin{pmatrix}
0 & a & \dd & f\\
-a' & 0 & b & e\\
-\dd' & -b' & 0 & c\\
-f' & -e' & -c' & 0
\end{pmatrix},$$
with $a,b,c,\dd,e,f \geq 0$. 
If $D = \operatorname{diag}(d_1, d_2, d_3, d_4)$ is the skew-symmetrizer then the upper triangular companion is:
$$U_B = \begin{pmatrix}
d_1 & -d_1a & -d_1\dd & -d_1f\\
0 & d_2 & -d_2b & -d_2e\\
0 & 0 & d_3 & -d_3c\\
0 & 0 & 0 & d_4
\end{pmatrix}.$$
Let 
$$M_4(B) = aa'+bb'+cc'+\dd \dd' + e e' + ff' + abd' + bce' + cdf' + aef' + abcf',$$
$$\det(B) = d_1 d_2^{-1} d_3^{-1} d_4^{-1} (d_2 bf + d_3ac - d_2\dd e)^2.$$
We find
$$\Delta(t) = (t-1)^4 + \det(B) t^2 + M_4(B) t(t-1)^2.$$
\end{example}

We generalize this definition to all linearly ordered matrices.

\begin{definition}
\label{def:markov}
The \emph{Markov invariant} $M_B$ of a skew-symmetrizable matrix $B$ is $n$ more than the coefficient of $t^{n-1}$ in $\Delta_B(t)$. Equivalently, $M_B = n - \operatorname{Tr}(U^{-T} U)$.
\end{definition}

We now briefly mention a few other invariants.

\begin{lemma}
The multiset of diagonal entries in an upper triangular matrix is preserved by the signed braid group action. 
\end{lemma}

\begin{example}
\label{eg: HM eg}
Let $B$ be a skew-symmetrizable matrix with skew-symmetrizer $D$.
We construct another companion matrix as follows.
Take $S = D^{1/2} B D^{-1/2}$ and form a companion matrix $W$ from the negative upper triangular part of $S$ with $1$'s on the diagonal. 
Continuing with $B,B'$ as in~\eqref{eg:small B}, we have
$$W_B = \begin{pmatrix} 1 & -\sqrt 2 & -\sqrt 2 \\ 0 & 1 & -4 \\ 0 & 0 & 1  \end{pmatrix}.$$
Note that $W_B$ is $D^{-1/2} U_B D^{-1/2}$. 
Thus $W_B$ is congruent to $W_{B'}$ (because $U_B$ and $U_{B'}$ are), and the associated invariants satisfy $\det(tW_B - W_B^T) \det(D) = \det(t U_B - U_B^T)$.
This generalizes the (conjecturally binary) invariant discovered in \cite[Definition 1.1]{HM}.
\end{example}

\begin{remark}
In \cite[Definition 1.3]{HM} they define another similar mutation invariant which we do not know how to generalize. This appears to be an analog of one of the constructions in Example~\ref{eg:direct def fails}.
\end{remark}

\begin{definition}
\label{def:mod4 invariant}
Let $B$ be a linearly ordered skew-symmetrizable matrix (not necessarily proper).
The function $\delta(B) = \Delta_B(-1) \operatorname{mod} 4$ is a mutation invariant (set $t=-1$ in Example~\ref{eg: HM eg} and use~\cite{HM}).  
\end{definition}

If $B$ is skew-symmetric, this agrees with Casals' invariant up to a sign~\cite{C}.

Example~\ref{eg:direct def fails} shows that two reasonable variations of Definition~\ref{def:companion} do not work.

\begin{example}
\label{eg:direct def fails}
Let $B, B'$ be as in Example~\ref{eg:small B}.
We cannot directly use the definition in \cite[Definition~4.2]{FN}, as there is no upper triangular matrix $U$ such that
$$-B = U-U^T.$$
Still, we could take the upper triangular part, negate it, and add the identity:
$$V_{B} = \begin{pmatrix} 1 & -1 & -2 \\ 0 & 1 & -8 \\ 0 & 0 & 1  \end{pmatrix}.$$
We find $\det(tV_B - V_B^T) = t^{3} + 82 t^{2} - 82 t - 1$.
This is much more sensitive to the choice of linear ordering: the only ordering which results in the same polynomial is $(3,1,2)$ (in particular, the cyclically equivalent order $2 \prec 3 \prec 1$ has invariant $\det(tV_{\pi(B)} - V_{\pi(B)}^T) = t^{3} + 5 t^{2} - 5 t - 1$).
Worse still we find that $V_B$ is not integrally congruent to $V_{\pi(B')}$ for any permutation $\pi$.

Alternatively, we could replace $B$ with its skew-symmetrized version $DB$. 
In this case the companion is the usual unipotent companion of the skew-symmetric matrix $DB$:
$$U_{DB} = \begin{pmatrix} 1 & -2 & -4 \\ 0 & 1 & -8 \\ 0 & 0 & 1  \end{pmatrix}.$$
Cyclic shifts of the linear order are integrally congruent.
However, again there is no $\pi$ such that $U_{DB}$ is integrally congruent to $U_{\pi(DB')}$.
\end{example}

For skew-symmetric matrices, the integral congruence class of $B$ is itself a mutation invariant.
The same is not true for skew-symmetrizable matrices.

\begin{example}
Let $B, B'$ be as in Example~\ref{eg:small B}.
We note that $B$ and $B'$ are in the same $GL(\mathbb Z)$-double-coset (their Smith Normal Forms are the same).
However, they are not integrally congruent.
Even the characteristic polynomials of their cosquares disagree.
\end{example}

\section{Hereditary algebras and categorification of cluster algebras}
\label{sec:hereditary and categorification}

This section, first of all, recalls basic definitions of representation theory of a hereditary algebra $A$, and the theory of exceptional sequences in the bounded derived category of $A$-modules, $D^b(A)$. Exceptional sequences in $D^b(A)$ provide a categorical lift for the exceptional sequences of roots which we have already discussed. This representation-theoretic machinery was used to study acyclic cluster algebras in \cite{ST}. We recall the two main results as Theorems \ref{st-main} and \ref{recover-b}. We also pull out a key technical result as Proposition~\ref{good-order}.

We intend that the way in which the structure of exceptional sequences in $D^b(A)$ parallels the combinatorics of exceptional sequences of roots, as explained in Proposition \ref{prop:agree}, will make this a relatively accessible entry-point to the representation theory of hereditary algebras. For a reader who prefers to avoid representation theory to the extent possible, it should be relatively straightforward to read the rest of the paper, accepting Proposition~\ref{good-order} as a black box.

\subsection{Representation theory of hereditary algebras}

In this subsection, we recall some basics of the representation theory of hereditary algebras. A general reference for this material is \cite{deng-du-parshall-wang}.
The goal of this subsection is to show that a hereditary algebra defines a bilinear lattice, as discussed in Subsection~\ref{subsec:bilinear lattices}; we will subsequently be interested in seeing the interplay between the representation theory and the combinatorics of the lattice.

\begin{definition}
  A finite dimensional algebra over a field $\mathbb F$ is called \emph{hereditary} if any submodule of a projective module is projective.\end{definition}

  The path algebra of a quiver without oriented cycles is an example of a finite dimensional hereditary algebra, but if $\mathbb F$ is not algebraically closed, then not all finite dimensional hereditary algebras over $\mathbb F$ are Morita equivalent to an algebra of this form.

  Fix $A$ a finite dimensional hereditary algebra.

  \begin{definition} The abelian category of finite dimensional left $A$-modules is denoted $\mod A$. From now on, when we refer to $A$-modules, we always mean finite dimensional left $A$-modules.
    
  An $A$-module is \emph{indecomposable} if it not isomorphic to the direct sum of two non-zero modules. We write $\ind \mod A$ for the indecomposable $A$-modules.
  \end{definition}

\begin{definition} A \emph{complex} of $A$-modules is by definition a sequence $X_i\in \mod A$ for $i\in \mathbb Z$, together with a collection of maps $d_i:X_i\rightarrow X_{i+1}$, such that $d_{i+1}\circ d_i=0$ for all $i$. A complex is \emph{bounded} if all but finitely many of its modules are zero.  A complex is called a \emph{stalk complex} if it is non-zero in exactly one degree.
\end{definition}

\begin{definition} The \emph{bounded derived category of $A$-modules}, denoted $D^b(A)$ is, by definition, a category whose objects are the bounded complexes of finite dimensional left $A$ modules. It is equipped with an auto-equivalence $\Sigma$. By definition, the auto-equivalence satisfies $\Sigma(X)_i=X_{i+1}$, and $\Sigma(d)_i=-d_{i+1}$. 
It is a little subtle to define the morphisms (or even the isomorphisms!) in this category, so we shall not do so. 
\end{definition}

There is an inclusion of $\mod A$ into $D^b(A)$, where the module $M$ is sent to the stalk complex having $M$ in degree zero and 0 in every other position. We tacitly identify $M$ with its image under this inclusion when convenient. 
If $M$ is an indecomposable $A$-module, then $\Sigma^iM$ is an indecomposable object in $D^b(A)$ for any $i$. The following converse is particular to the hereditary setting.

\begin{proposition} Let $A$ be a finite-dimensional hereditary algebra.
Any  indecomposable object of $D^b(A)$ is isomorphic to a stalk complex $\Sigma^i M$ for $M$ an indecomposable $A$-module.\end{proposition}

    Let us suppose that $A$ has $n$ isomorphism classes of simple objects. Fix a numbering for them as $S_1,\dots,S_n$.

\begin{definition}\label{k0} The Grothendieck group of $D^b(A)$, denoted 
  $K_0(D^b(A))$, is a free abelian group of rank $n$, with a basis given by the set of classes of the $S_i$ (or more precisely, of complexes with homology $S_i$ in degree zero and zero elsewhere).

Any object $X\in D^b(A)$ determines a class $[X]$ in $K_0(D^b(A))$. For $X\in \Sigma^m(\mod A)$, we have $[X]=(-1)^m \sum_{i=1}^n a_i[S_i]$, where $a_i$ is the number of occurrences of $S_i$ in a composition series for $X$. It is also possible to write $a_i=\dim_{\End(S_i)}\Hom(P_i,\Sigma^{-m}X)$.
\end{definition}

\begin{remark}
As the elements $[S_1],\dots,[S_n]$ form a basis for $K_0(D^b(A))$, we may identify $K_0(D^b(A))$ with $\mathbb Z^n$ whenever desirable. 
In order to do this, it is important that we have fixed once and for all the numbering of our simple modules. 
\end{remark}

\begin{theorem} \label{thm:bilinear form for derived category}
  Let $A$ be a finite-dimensional hereditary algebra.
  There is a bilinear form on $K_0(D^b(A))$ defined by
  \begin{equation}\label{def:bilinear form} \langle [X],[Y]\rangle = \sum_{i\in\mathbb Z} (-1)^i\dim_{\mathbb F} \Hom(X,\Sigma^i(Y)). \end{equation}
\end{theorem}
The sum is well-defined because only finitely many terms in it are non-zero. 

Note that on the face of it the right-hand side of~\eqref{def:bilinear form} would depend on $X$ and $Y$ as representations, and indeed the individual terms in the sum do depend on $X$ and $Y$, rather than just on $[X]$ and $[Y]$. The main content of the theorem is that the alternating sum only depends on $[X]$ and $[Y]$.

The bilinear form $\langle \cdot,\cdot \rangle$ is typically neither symmetric nor anti-symmetric. Define another bilinear form $\lsym\cdot,\cdot\rsym$ as the symmetrization of $\langle \cdot,\cdot \rangle$, i.e. $$\lsym x,y\rsym=\langle x,y\rangle + \langle y,x\rangle.$$ 

We can now make precise the connection between the language of bilinear lattices, roots, and exceptional sequences of roots, and the representation-theoretic language we have been developing in this section.

\begin{proposition}\label{translation}
$K_0(D^b(A))$, equipped with the non-degenerate bilinear form $\langle \cdot,\cdot \rangle$, is a bilinear lattice. \end{proposition}

\subsection{Exceptional sequences in $D^b(A)$}
\label{sec:mutate exceptional}

There is a notion of exceptional sequences in the setting of representations of hereditary algebras, developed by Crawley-Boevey and Ringel \cite{CB,R}. In this section, we will present this material, showing how it corresponds to the notions we have already discussed for bilinear lattices. (See Proposition~\ref{prop:agree} for the precise statement.)

\begin{definition}
  An object $X$ in $D^b(A)$ is called \emph{exceptional} if it is indecomposable and $\Ext^1(X,X)=0$.
\end{definition}

The following fact about exceptional modules turns out to be very useful, as it means that, in order to specify an exceptional object in this domain, it suffices to specify its class in $K_0(D^b(A))$. 

\begin{lemma}\label{unique lift} Given a class in $K^0(D^b(A))$, there is at most one exceptional indecomposable object in $\ind \mod A \cup \Sigma^{-1}(\ind \mod A)$ with that class.\end{lemma}

\begin{definition}  
  An \emph{exceptional sequence in $D^b(A)$} is a sequence $(X_1,\dots,X_r)$ of objects in $D^b(A)$ such that each $X_i$ is exceptional and $\Ext^k(X_j,X_i)=0$ for all $j>i$, and all $k\in \mathbb Z$.

It will sometimes be useful to notate exceptional sequences in $D^b(A)$ slightly differently. 
Suppose $X_1, \ldots X_r$ are exceptional objects, but not necessarily arranged as an exceptional sequence.
For a total order $\prec$ on $1, \ldots, r$ we say $(X_i, \prec)$ is an exceptional sequence if $j \succ i$ implies $\Ext^k(X_j, X_i)=0$ for all $k$. 
\end{definition}

We recall a useful fact about exceptional sequences:

\begin{lemma}[{\cite[Lemma 1.1]{BRT}}] \label{BRT-lemma}
For $A$ a hereditary algebra, if $(X_1,\dots,X_r)$ is an exceptional sequence in $D^b(A)$, then, for $i<j$, there is at most one $k$ such that $\Ext^k(X_i,X_j)\ne 0$. \end{lemma}


Let $(X,Y)$ be an exceptional sequence in $D^b(A)$. By Lemma \ref{BRT-lemma}, there is at most one $i$ such that $\Hom(\Sigma^iX,Y)\ne 0$. 
If there is no such $i$, we define $m_X(Y)=Y.$
When such an $i$ exists, there is a natural map from $\Hom(\Sigma^iX,Y)\otimes_{\End(X)} \Sigma^iX \rightarrow Y$. Concretely, we take as many copies of $\Sigma^iX$ as the dimension of $\Hom(\Sigma^iX,Y)$ over $\End(X)\simeq\End(\Sigma^i(X))$, and then we map each of them into $Y$ by a different basis element of $\Hom(\Sigma^iX,Y)$. 
Define $m_X(Y)$ to be the cone of this map, so that we have a triangle:
\begin{equation}\label{braid-ex} \Hom(\Sigma^iX,Y)\otimes_{\End(X)} \Sigma^iX \rightarrow Y \rightarrow m_X(Y)\rightarrow \end{equation}
This defines $m_X(Y)$ up to isomorphism. 


Recall from Definition~\ref{def:artin braid group} the braid group $\mathbf B_r$.
We can lift the signed braid group action from Proposition~\ref{prop:braid action}.

\begin{theorem}
\label{thm:braid exceptional objects}
There is an action of the framed braid group $\mathbf B_r \ltimes \mathbb{Z}^r$ on the collection of exceptional sequences of length $r$, as follows.

$$\sigma_i(X_1,\dots,X_i,X_{i+1},\dots,X_r)=(X_1,\dots,m_{X_i}(X_{i+1}),X_i,\dots, X_r),$$
$$e_i(X_1,\dots,X_i,\dots,X_r)=(X_1,\dots,\Sigma X_i,\dots,X_r).$$
That is to say, the action of $\sigma_i$ changes only the entries in positions $i$ and $i+1$. It moves $X_i$ into position $i+1$, and puts $m_{X_i}(X_{i+1})$ in position $i$. 
The action of $e_i \in \mathbb{Z}^r$ acts by applying the auto-equivalence $\Sigma$ to the $i$th entry.
\end{theorem}


\begin{figure}
\begin{tikzpicture}
\pic[
braid/.cd,
every strand/.style={ultra thick},
width = 1.25cm,
] (braidcoords) {braid={s_2^{-1} s_1 }};
\node[above] at (braidcoords-1-s) {$X_1$};
\node[above] at (braidcoords-2-s) {$X_2$};
\node[above] at (braidcoords-3-s) {$X_3$};

\node[below] at (braidcoords-3-e) {$m_{X_1}(X_3)$};
\node[below] at (braidcoords-1-e) {$X_1$};
\node[below] at (braidcoords-2-e) {$m_{X_3}^{-1}(X_2)$};
\end{tikzpicture}
\caption{The exceptional sequence $(X_1, X_2, X_3)$ and $\sigma_1 \sigma^{-1}_2(X_1, X_2, X_3) = (m_{X_1}(X_3), X_1, m_{X_3}^{-1}(X_2))$, shown connected by the braid diagram of $\sigma_1 \sigma^{-1}_2$. With our conventions, the uncrossed (topmost) strands always depict objects which are in both exceptional sequences. 
}
\label{fig:braid strands}
\end{figure}
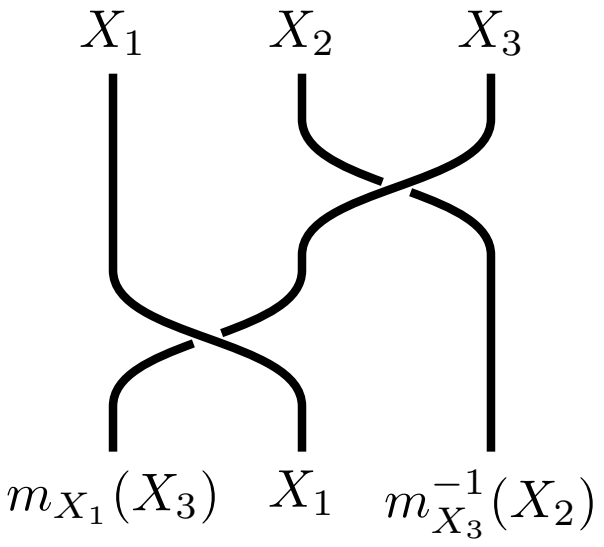

Proposition~\ref{prop:compute m} describes a way to calculate $[m_X(Y)]$. Since $m_X(Y)$ is exceptional, 
knowing $[m_X(Y)]$ suffices to determine $m_X(Y)$ up to an application of $\Sigma^2$. 
This lemma is also important because it helps makes the connection between the braid group action on exceptional sequences of roots and the braid group action on exceptional sequences in $D^b(A)$. 




\begin{proposition} [\cite{CB,R}]
\label{prop:compute m} If $(X,Y)$ an exceptional sequence in $D^b(A)$, then $[X]$ and $[Y]$ are roots, and 
$[m_X(Y)]= s_{[X]}([Y])$.\end{proposition}

We include a simple proof because it is instructive.

\begin{proof}
  Since $X$ is exceptional, $\lsym [X],[X]\rsym \ne 0$, so we can define $s_{[X]}$ as in Definition \ref{def:roots}, though for now we do not know that $[X]$ is a root, which amounts to saying that for $\beta \in K_0(D^b(A))$, we do not know that $s_{[X]}(\beta)\in  K_0(D^b(A))$, rather than in $K_0(D^b(A))\otimes_{\mathbb Z}\mathbb Q$.
  
  Again since $X$ is exceptional, $\End(X)$ is a (possibly skew) field. Thus, for any $Z\in D^b(A)$, we have that $\Hom(X,\Sigma^i(Z))$ is a vector space over $\End(X)$ for each $i$. This implies that
  $$s_{[X]}([Z])=[Z]-\sum_{i\in \mathbb Z} (-1)^i \dim_{\End(X)}\Hom(\Sigma^i(X),Z)[X]$$
  This lies in $K_0(D^b(A))$, so it follows that $[X]$ is a root.
  
We now prove that $[m_X(Y)]= s_{[X]}([Y])$.
If $\Hom(\Sigma^j(X),Y)=0$ for all $j$ then $s_{[X]}([Y]) = [Y] = [m_{X}(Y)].$ 
Otherwise let $j$ be the unique index such that $\Hom(\Sigma^j(X),Y)\ne 0$. By definition, we have a distinguished triangle:

  $$ \Hom(\Sigma^j(X),Y)\otimes_{\End(X)} \Sigma^j(X) \rightarrow Y \rightarrow m_X(Y)\rightarrow$$

  Therefore, by the definition of $K_0(D^b(A))$, we have
  $$[m_X(Y)]=[Y]- (-1)^{j}\dim_{\End(X)}\Hom(\Sigma^j(X),Y) [X].$$

This agrees with the formula we had previously calculated for $s_{[X]}([Y])$ (substituting $Y$ for $Z$, and using the fact that $\Hom(\Sigma^i(X),Y)$ is zero for $i\ne j$).
\end{proof}

From the previous proposition, the following proposition is immediate. 

\begin{proposition}\label{prop:agree} If $(X_1,\dots,X_r)$ is an exceptional sequence in $D^b(A)$, then the corresponding sequence $([X_1],\dots,[X_r])$, which we also write as $[(X_1,\dots,X_r)]$, is an exceptional sequence in $K_0(D^b(A))$.
  Further, the framed braid group action on exceptional sequences in $D^b(A)$ induces a signed braid group action on the corresponding exceptional sequence in $K_0(D^b(A))$.

  More precisely, for $g\in \mathbf B_r$,
  $$[g\circ(X_1,\dots,X_n)]=g\circ[(X_1,\ddots,X_n)].$$
  Also:
  $$[(X_1,\dots,\Sigma^\pm(X_i),\dots,X_n)]=\rho_i\circ[(X_1,\dots,X_n)].$$
\end{proposition}

From Proposition \ref{prop:agree} and Lemma \ref{lem:max-len}, we deduce:

\begin{corollary} The maximum length of an exceptional sequence in $D^b(A)$ is $n$, the rank of $A$.\end{corollary}

Consequently, exceptional sequences in $D^b(A)$ which are of length $n$ are also called complete.

We need one more fact about exceptional sequences. Given a collection $X_i$ of indecomposable $A$-modules, define its $\Hom$-$\Ext$ quiver to be the directed graph whose vertices are the indecomposables, and with an arrow from $X_i$ to $X_j$ for $i\ne j$ if $\Hom(X_i,X_j)$ is nonzero, or $\Ext^1(X_j,X_i)$ is nonzero. (Note the reversal of the order of the arguments between $\Hom$ and $\Ext^1$!)

It is well known that if $A$ is of finite representation type (and, as always, hereditary) then the Auslander--Reiten quiver is directed, and the $\Hom$-$\Ext$ quiver of any collection of indecomposable modules is therefore acyclic (i.e., has no oriented cycles). This is no longer true if $A$ is not of finite representation type. However, the following is still true:

\begin{proposition}[{\cite[Theorem 1.4]{BRT}}] \label{Hom-Ext} Let $(X_1,\dots,X_r)$ be an exceptional sequence of $A$-modules. Then the $\Hom$-$\Ext$ quiver for $\{X_i\}$ is acyclic. \end{proposition}

An exceptional sequence $\mathcal E$ in $D^b(A)$ gives rise to an exceptional sequence in $\mod A$ by applying a suitable power of $\Sigma$ to each object. (Recall that the condition of forming an exceptional sequence is insensitive to such shifts.) We define the $\Hom$-$\Ext$ quiver of $\mathcal E$ to be the $\Hom$-$\Ext$ quiver of the corresponding sequence in $\mod A$. 

\subsection{Understanding acyclic cluster algebras using exceptional sequences}
\label{subsec:understanding}

In this subsection, we recall the main results from \cite{ST}. However, we will not rely on them; rather, we will reprove them in the course of the paper. One justification for doing so is that they naturally fall out of our proof that acyclic cluster algebras are totally proper. Another is that the route to the main results of \cite{ST} which we obtain is noticeably different from that of \cite{ST}. While we reuse some of the setup and arguments from \cite{ST}, we avoid the use of the ``frameworks'' of \cite{RS}. In our view, this makes the argument more direct.

Let $B^{t_0}=(b_{ij})$ be an acyclic, skew-symmetrizable $n\times n$ integer matrix, with symmetrizer $D=\operatorname{diag}(d_1,\dots,d_n)$. For convenience, assume that $b_{ij}\geq 0$ for $i<j$. 
Let $\mathbb F$ be a field, and $\mathbb F_i$ an extension of $\mathbb F$ of degree $d_i$. Then \cite{ST} considers a tensor algebra $A$ having $n$ pairwise non-isomorphic simple modules $S_1,\dots,S_n$. In the case that $B$ is skew-symmetric, $A$ can be taken to be the path algebra of a quiver with vertices numbered 1 to $n$ and $b_{ij}$ arrows from $i$ to $j$ for $i<j$. 

The details of the construction are not so important for us here, but we will need the following facts, from \cite[Section 2.1]{ST}:
\begin{itemize}
\item $\End(S_i)=\mathbb F_i$. 
\item For $i<j$, we have $\dim_{\mathbb F_i}\Ext^1(S_i,S_j)=b_{ij}$ and $\dim_{\mathbb F_j}\Ext^1(S_i,S_j)=-b_{ji}$.
\item $\Ext^1(S_i,S_j)=0$ for $i\geq j$. \end{itemize}
Since $\Hom(S_i,S_j)=0$ for $i\ne j$ by Schur's lemma, the final point above implies that $(S_1,\dots,S_n)$ is an exceptional sequence. Since $A$ has $n$ pairwise non-isomorphic simple modules, this exceptional sequence is complete.

\begin{definition}
\label{def:non-crossing seq}
A complete exceptional sequence $(Y_1,\dots,Y_n)$ is called \emph{non-crossing} if:
\begin{itemize}
\item Each $Y_i$ is either in $\mod A$ or $\Sigma^{-1}(\mod A)$.
\item $\Hom(Y_i,Y_j)=0=\Ext^{-1}(Y_i,Y_j)=0$ for $i\ne j$.
\end{itemize}
\end{definition}

The exceptional sequence $(S_1,\dots,S_n)$ is a non-crossing exceptional sequence. 

We next give several results relating seeds to expectional sequences.
This will require the following vectors.

\begin{definition}
Fix a skew-symmetrizable matrix $B^{t_0}$. 
Then the \emph{principal framing} of $B^{t_0}$ is the $2n\times n$ matrix denoted $\widetilde B^{t_0}$, whose top $n\times n$ part consist of $B^{t_0}$, and whose lower part is an identity matrix $I_n$. 
These matrices can be mutated exactly as in Definition~\ref{def:mutation}: either using the entrywise definition or by enlarging the matrices $J,E$.
Thus we can associate a $2n\times n$ matrix 
$\widetilde B^t$ to each vertex $t$ of the infinite $n$-regular tree $\mathbb{T}_n$. 
The top $n\times n$ part of $\widetilde B^t$ is $B^t$. 
The columns of the bottom $n\times n$ part of 
$\widetilde B^t$ are called the $c$-vectors of $t$, denoted $c_1^t,\dots,c_n^t$. 
Each $c^t_i$ is naturally associated to a particular half-edge of the infinite tree incident to the vertex $t$. 
\end{definition}

The main result of \cite{ST} is the following:

\begin{theorem}[{\cite[Theorem 1.1]{ST}}]\label{st-main} Fix a cluster $t$. Each $c$-vector $c_i^t$ for $1\leq i\leq n$ is the class in $K_0(D^b(A))$ of an exceptional indecomposable object $X_i^t$ from $\mod A$ or $\Sigma^{-1}(\mod A)$. Further, 
there exists a total order $\prec^t$ on $\{1,2,\dots, n\}$ such that $(X^t_i,\prec^t)$ is a non-crossing exceptional sequence. 
\end{theorem}

For the initial cluster $t_0$, we can take $X_i^{t_0}=S_i$.

Further, we have the following property, which allows us to recover $B^t$ from $X_1^t,\dots,X_n^t$.

\begin{theorem}[{\cite[Remark 7.3]{ST}}]\label{recover-b} For $t$ a cluster, the entries in $B^t$ can be recovered in the following way:
  $$B_{ij}^t 
=  \frac{1}{d_j}\langle[X^t_j], [X^t_i]\rangle  - \frac{1}{d_i} \langle[X^t_i], [X^t_j]\rangle $$
\end{theorem}


In the previous theorem, because the $X_i^t$ form an exceptional sequence, for any $i\ne j$, either $\langle[X^t_j], [X^t_i]\rangle = 0$ (when $j \succ^t i$) or $\langle[X^t_i], [X^t_j]\rangle = 0$  (when $j \prec^t i$). That is to say, at least one of the two terms in the expression above for $B_{ij}^t$ is zero. 

Another way of phrasing Theorem~\ref{recover-b} is that $B^t = (U^t D^{-1})^T - D^{-1} U^t$ 
where $D$ is the skew symmetrizer of $B$ and $U^t = (\langle [X_i^t], [X_j^t]\rangle)_{ij}$ is an upper triangular matrix with diagonal $D$. 
Multiplying both sides by $D$, we see that $U^t$ is the upper triangular companion matrix of $B^t$ by Proposition~\ref{prop:def U}.

We will now present a key point in the proof of Theorems \ref{st-main} and \ref{recover-b}, which will also be essential for our re-proof, as well as in showing that acyclic cluster algebras are totally proper.

Let $(X_j,\prec)$ be a non-crossing exceptional sequence, and fix an index $i$. Define:
\begin{align*} J_1(i)&=\{j\mid \Ext^2(X_j,X_i)\ne 0\}\\
  J_2(i)&=\{j\mid \Ext^1(X_j,X_i)\ne 0\}\\
  J_3(i)&=\{j\mid \Ext^1(X_i,X_j)\ne 0\}\\
  J_4(i)&=\{j\mid \Ext^2(X_i,X_j)\ne 0\}\end{align*}

\begin{remark}
\label{rem:Js disjoint and one is empty}
Note that, by Lemma \ref{BRT-lemma}, the sets $J_1(i)$, $J_2(i)$, $J_3(i)$, and $J_4(i)$ are disjoint, and since $X_i$ is exceptional, $i$ is in none of them. Further, if $X_i\in \mod A$, then $J_1(i)$ is empty, while of $X_i\in \Sigma^{-1}(\mod A)$, then $J_4(i)$ is empty.
\end{remark}

The proof of the following proposition is contained in the proof of \cite[Lemma 4.18]{ST}. For self-containedness, we reproduce it here.

\begin{proposition}[\cite{ST}]\label{good-order} Let $(X_j,\prec)$ be a non-crossing exceptional sequence, with the sets $J_1(i),\dots, J_4(i)$ defined as above. Then
 there exists a total order $\prec_i$ such that $(X_j,\prec_i)$ is a non-crossing exceptional sequence, and $$J_1(i)\prec_iJ_2(i)\prec_i i \prec_iJ_3(i)\prec_iJ_4(i).$$
\end{proposition}

Here, when we write $F\prec_i G$, we mean that $f \prec_i g$ for all $f\in F$ and all $g\in G$.

\begin{proof}
  Since $i$ is fixed, we will write $J_1$ for $J_1(i)$, and similarly for $J_2,J_3,J_4$.
  Suppose that $X_i\in \mod A$; the case where $X_i\in \Sigma^{-1}(\mod A)$ is symmetric.
  It follows that $J_1=\emptyset$. Because of the non-zero $\Ext$ groups guaranteed by the definion of $J_2, J_3$, and $J_4$, we know that $J_2 \prec i \prec J_3\cup J_4$, and the same will hold for any exceptional sequence order on the $X_j$. All we need to show, then, is that there is an exceptional sequence order $\prec_i$, in which $J_3\prec_i J_4$. 

  We divide $J_3$ into two subsets, $J_3^{0}$ and $J_3^{-1}$, where $J_3^0$ indexes the objects from $J_3$ in $\mod A$, and $J_3^{-1}$ indexes the objects in $\Sigma^{-1}(\mod A)$. Since $(X_j,\prec)$ is non-crossing, we know that in checking for exceptionalness, we only have to consider $\Ext^1$ and $\Ext^2$. Then we see that we can put $J_3^{0}$ before $J_3^{-1}$ and $J_4$, because for $p\in J_3^0$ and $q\in J_3^{-1} \cup J_4$, we necessarily have $\Ext^1(X_q,X_p)=0=\Ext^2(X_q,X_p)$. Finally, we consider the Hom-Ext quiver of $\{\Sigma X_j\mid j\in J_3^{-1}\cup J_4\}\cup \{X_i\}$. We observe that $\Hom(X_i,\Sigma X_j)\ne 0$ for $j\in J_3^{-1}$ and $\Ext^1(X_i,\Sigma X_j)\ne 0$ for $j\in J_4$. Thus, in the Hom-Ext quiver, there are arrows from the elements of $J_4$ to $i$ and from $i$ to $J_3^{-1}$. Since this Hom-Ext quiver is acyclic by Proposition \ref{Hom-Ext}, there cannot be any arrows from $J_3^{-1}$ to $J_4$. This means $\Ext^1(X_q,X_p)=0$ for $p\in J_3^{-1}$ and $q\in J_4$, but these are the only $\Ext$ groups between them which might be non-zero, since they all appear in $\Sigma^{-1}(\mod A)$. Thus, there is an exceptional sequence ordering $\prec_i$ in which $J_3^{0}\prec_iJ_3^{-1}\prec_iJ_4$, and this completes the proof.
\end{proof}

\begin{example}
  \label{eg:companion}
Consider the acyclic, skew-symmetrizable matrix
$$B^{t_0}:= B = \begin{pmatrix} 0 & 2 & 3 \\ -1 & 0 & 2 \\ -3 & -4 & 0\end{pmatrix}$$
whose skew-symmetrizing matrix is $D = \operatorname{diag}(1,2,1)$.
Now construct objects $S_i$ as described at the start of the section. 
We consider the matrix $U = (u_{ij})$ with $u_{ij} = \langle [S_i], [S_j]\rangle$, shown below:
$$U = \begin{pmatrix} 1 & -2 & -3 \\ 0 & 2 & -4 \\ 0 & 0 & 1 \end{pmatrix}.$$
Because $(S_1, S_2, S_3)$ is exceptional, $U$ is upper triangular. Note also that the entries above the diagonal are negative. 
In agreement with Theorem~\ref{recover-b}, we see that $DB = U^T-U$.

Now we braid this exceptional sequence at index $2$, $$\sigma_2(S_1, S_2, S_3) = (S_1, m_{S_2}(S_3), S_2).$$ 
Given any exceptional sequence we can construct a matrix $B$ as in Theorem~\ref{recover-b}, and similarly form an upper triangular matrix $U$ using the pairings $\langle [X_i], [X_j]\rangle$.
The corresponding matrices to $(S_1, m_{S_2}(S_3), S_2)$ are:
$$B' = \begin{pmatrix} 0 & 11 & 2 \\ -11 & 0 & -4 \\ -1 & 2 & 0\end{pmatrix} \quad U' = \begin{pmatrix} 1 & -11 & -2 \\ 0 & 1 & 4 \\ 0 & 0 & 2 \end{pmatrix}$$
(note the skew-symmetrizing matrix of $B'$ is $D' = \text{diag}(1,1,2)$).
The matrix $B'$ is very similar to the mutated linearly ordered matrix (with linear order $1 \prec' 3 \prec' 2$)
$$\mu^{+}_2(B) = \begin{pmatrix} 0 & 11 & -2 \\ -11 & 0 & 4 \\ 1 & -2 & 0\end{pmatrix}.$$
Indeed, $\mu^{+}_2(B)$ (using matrix mutation) is the matrix associated with the exceptional sequence $(S_1, m_{S_2}(S_3), \Sigma S_2)$. 
One can check that this exceptional sequence is non-crossing. 
The exceptional sequence $(S_1, m_{S_2}(S_3), S_2)$ is \emph{not} non-crossing, as 
$$\Hom(m_{S_2}(S_3),S_2) \neq 0.$$
\end{example}

\begin{remark}
We note that exceptional sequences associated to $t \in \mathbb T$ also correspond, via roots in a boolean lattice, to generators of a Coxeter group $G$.
The group $G$ is a mutation invariant. 
The papers \cite{GM} and \cite{FST2} describe how to identify the relations on these generators (and thus recover a description of $G$ from the data of any $t$). 
It would be interesting to attempt to recover this data directly from the exceptional sequences.
\end{remark}

\pagebreak[2]

\section{Mutation-acyclic matrices are totally proper}
\label{sec:acyclic totally proper}

In this section we prove the following:

\begin{theorem}
\label{thm:acyclic totally proper}
Suppose $B$ is a mutation-acyclic skew-symmetrizable matrix.
Then there is a linear order $\prec$ such that $(B, \prec)$ is totally linearly proper.
\end{theorem}

We prove this via the categorification approach introduced in the previous section. Let $B^{t_0}$ be an acyclic skew-symmetrizable $n\times n$ integer matrix,
with skew-symmetrizer $\operatorname{diag}(d_1,\dots,d_n)$. 
  Let $A$ be the hereditary algebra
  defined in Section \ref{subsec:understanding}. Let $t$ be a cluster. We say that a noncrossing exceptional sequence $(X^t_i,\prec^t)$ in $D^b(A)$ is $t$-acceptable if:
  \begin{itemize}
  \item $[X_i^t]=c_i^t$
    \item The entries in $B^t$ can be recovered from the exceptional sequence in the following way:
  \begin{equation} B_{ij}^t 
=  \frac{1}{d_j}\langle[X^t_j], [X^t_i]\rangle  - \frac{1}{d_i} \langle[X^t_i], [X^t_j]\rangle \label{recover-b-eq} \end{equation}
\end{itemize}

In this section, we prove the following theorem, which has Theorems \ref{st-main},
\ref{recover-b}, and \ref{thm:acyclic totally proper} as immediate consequences.

\begin{theorem}\label{thm: main}
  Let $B^{t_0}$ be an acyclic skew-symmetrizable $n\times n$ integer matrix,
  with skew-symmetrizer $\operatorname{diag}(d_1,\dots,d_n)$. 
  Let $A$ be the hereditary algebra
  defined in Section \ref{subsec:understanding}. Then for each $t\in \mathbb T_n$, there is a $t$-acceptable exceptional sequence $(X_i^t,\prec)$ in $D^b(A)$, and
  $\prec^t$ is linearly proper. 
\end{theorem}

It is natural to ask whether the $t$-acceptable exceptional sequence for a cluster $t$ is unique. In general, it is not. The objects in it are uniquely determined by the condition that their classes in $K_0(D^b(A))$ agree with the $c$-vectors. As regards the linear order, there are typically a number of other linear orders which also give exceptional sequences. At the same time, viewing $\prec^t$ as a linear order on the indexing set for $B$, it belongs to a wiggle-equivalence class of linear orders. It turns out that these two larger sets match up perfectly.

\begin{lemma}\label{unique exceptional up to wiggles} For a given cluster $t$, assume that $(X_i^t,\prec^t)$ is a $t$-acceptable exceptional sequence.
  Then every $t$-acceptable exceptional sequence is of the form $(X_i^t,\prec)$ for some total order $\prec$, and the possible total orders are exactly the wiggle equivalence class of $\prec^t$. \end{lemma}

\begin{proof} The fact that there is no choice for the objects in the exceptional sequence follows immediately from the requirement that $[X_i^t]=c_i^t$
  together with Lemma \ref{unique lift}. It only remains to check that the total orders on $X_i^t$ which yield exceptional sequences are exactly the wiggle equivalence class of $\prec^t$.

  Suppose that $(X_i^t,\prec)$ defines an exceptional sequence and that $\prec'$ is related to $\prec$ by a single wiggle: say that $X_j^t,X_k^t$ are adjacent in $\prec$ with $X_j^t\prec X_k^t$, while
  the order induced by $\prec'$ is the same except that $X_k^t\prec' X_j^t$.
  Since $\prec$ and $\prec'$ are related by a wiggle, $B^t_{jk}=0=B^t_{kj}$.
  We know from (\ref{recover-b-eq}) that $$B^t_{jk}=\frac{1}{d_k}\langle[X^t_k], [X^t_j]\rangle  - \frac{1}{d_j} \langle[X^t_j], [X^t_k]\rangle.$$ Because the $X_i^t$ form an exceptional sequence, one of these terms is certainly zero, so in fact both are. Each of the two terms is an alternating sum of dimensions, but 
  by Lemma \ref{BRT-lemma}, at most one of them is non-zero, so in fact all of them are zero. It follows that $\Ext^i(X_j,X_k)=0=\Ext^i(X_k,X_j)$ for all $i$. Thus, $\prec'$ is also an exceptional sequence order. It follows that if we assume that $(X_i^t,\prec^t)$ is $t$-acceptable, then so is $(X_i^t,\prec')$ for any $\prec'$ in the wiggle equivalence class of $\prec^t$. 

  Conversely, suppose that $(X_i^t,\prec)$ and $(X_i^t,\prec')$ are both exceptional sequences. That is to say, $\prec$ and $\prec'$ are both linear extensions of the partial order $\triangleleft^t$ defined by the transitive closure of the relations $X_j^t \triangleleft^t X_k^t$ if $\Ext^i(X^t_k,X^t_j)\ne 0$ for any $i$. Two linear extensions of a poset are always related by a sequence of adjacent transpositions of incomparable elements. If $X^t_j$ and $X^t_k$ are incomparable in $\triangleleft^t$, it must be that $\Ext^i(X^t_j,X^t_k)=0=\Ext^i(X^t_k,X^t_j)$ for all $i$, so $\langle [X_j^t],[X_k^t]\rangle=0=\langle [X_k^t],[X_j^t]\rangle$. Thus, by (\ref{recover-b-eq}), each of the adjacent transpositions connecting $\prec$ and $\prec'$ is a wiggle, and thus $\prec'$ is in the wiggle equivalence class of $\prec$, as desired.
  \end{proof}

Given a cluster $t$ which has a $t$-acceptable exceptional sequence $(X_j^t,\prec^t)$, Proposition \ref{good-order} tells us that for any index $i$, there is an exceptional sequence order (equivalently, by the previous lemma an order on the indexing set of the rows and columns of $B$, wiggle-equivalent to $\prec^t$) which makes $i$ proper. 

\begin{lemma}\label{lem:orientations from J:new} Fix a cluster $t$ and an index $i$. Suppose that there is a $t$-acceptable exceptional sequence $(X_j^t,\prec^t)$.
  Let $\prec_i$ be an exceptional sequence order wiggle-equivalent to $\prec^t$ 
  such that  
$J_1(i) \prec_i J_2(i) \prec_i i \prec_i J_3(i) \prec_i J_4(i)$ (as guaranteed by Proposition \ref{good-order}, with $J_k(i)$ as in that proposition).
If $X_i \in \mod A$, then $(+)_i$ holds in $(B^t, \prec_i)$.
If instead $X_i \in \Sigma^{-1} (\mod A)$, then $(-)_i$ holds in $(B^t, \prec_i)$.
\end{lemma}

\begin{proof}
By (\ref{recover-b-eq}), the entries of $B$ are determined by the pairings $\langle [X^t_j], [X^t_k] \rangle$ and $\langle [X^t_k], [X^t_j] \rangle$.
Recall that $\dim \Ext^k(X,Y) = \dim \Hom(X, \Sigma^k(Y))$. 
Thus by Theorem~\ref{thm:bilinear form for derived category}:
if $j \in J_1(i) \sqcup J_3(i)$ then $i \rightarrow j$ in $K(B^t)$;
if $j \in J_2(i) \sqcup J_4(i)$ then $i \leftarrow j$ in $K(B^t)$.
If $X_i \in (\mod A)$ (resp. $\Sigma^{-1} (\mod A)$), then $J_1(i)$ (resp. $J_4(i)$) is empty (see Remark~\ref{rem:Js disjoint and one is empty}). 
Thus we see that $(+)_i$ (resp. $(-)_i$) holds for $i$.
\end{proof}

\begin{corollary}\label{ex implies proper} If there is a $t$-acceptable exceptional sequence $(X_i^t,\prec^t)$, then $(B^t,\prec^t)$ is linearly proper. \end{corollary}

\begin{proof} It follows from the lemma that for each $i$ there is an order $\prec_i$ such that $(+)_i$ or $(-)_i$ is satisfied, so the conditions for the converse direction to Proposition \ref{prop:block proper char} are met for all $i$, and $(B^t,\prec^t)$ is therefore linearly proper. \end{proof}

\begin{proof}[Proof of Theorem~\ref{thm: main}]
We may assume that $B^{t_0}=(b_{ij})$ is acyclic, with $b_{ij}\geq 0$ for $i<j$. 
We define an initial exceptional sequence in $D^b(A)$: $X_j = S_j$, ordered by a linear extension of the simple undirected (acyclic) graph $K(B^{t_0})$.
Note that the $c$-vectors are the standard basis vectors $e_i$, agreeing with the classes of the simple objects in $K_0(D^b(A))$. It is easy to check that this  exceptional sequence is $t_0$-acceptable. 
Thus the linearly ordered matrix $(B^{t_0}, \prec^{t_0})$ is proper by Corollary \ref{ex implies proper}. Thus, we have proved all the desired properties for the cluster $t_0$. 

Fix another seed $t \stackrel{i}{\text{---}} t' \text{---} \cdots \text{---} t_0$. 
We argue by induction on the distance from~$t$ to $t_0$ that there is a $t$-compatible exceptional sequence $(X_k^{t},\prec^{t})$. By Corollary \ref{ex implies proper}, once we have established the existence of a $t$-acceptable exceptional sequence as above, we also know that $(B^t,\prec^t)$ is linearly proper.

By the induction hypothesis, $t'$ is linearly proper and there exists a $t'$-acceptable exceptional sequence $(X_k^{t'},\prec^{t'})$.
Without loss of generality, say $X^{t'}_i \in \mod A$. Let $J_1(i),\dots,J_4(i)$ be as in Proposition~\ref{good-order}. By the hypothesis that $X_i^{t'}\in\mod A$, we have $J_1(i)=\emptyset$. By Lemma~\ref{good-order}, we can assume that $\prec^{t'}$ is ordered so that $J_2(i)\prec^{t'} i \prec^{t'} J_3(i) \prec^{t'} J_4(i)$.

Define an exceptional sequence $(Y_k,\prec)$ by braiding $X_i^{t'}$ over successive terms in the exceptional sequence $(X_k^{t'})$ until it has passed all the terms from $J_3(i)$, and then replacing $X_i^{t'}$ by $\Sigma X_i^{t'}$.

We claim that $(Y_k,\prec)$ is a $t$-acceptable exceptional sequence.
Since $(Y_k,\prec)$ was produced by applying braid moves to an exceptional sequence, it is certainly an exceptional sequence. To prove that it is noncrossing, we follow the argument from \cite[Lemma 4.18]{ST}.

We first check that all the objects are in $\mod A \cup \Sigma^{-1}(\mod A)$.
This is obvious except for $Y_k$ with $k\in J_3(i)$. By the approximation triangle (\ref{braid-ex}), we see that $Y_k$ admits a morphism from $X_k^{t'}$ and admits a morphism to $X_i^{t}$, and that establishes the result in this case as well.

Now we must check that $\Ext^{-1}(Y_j,Y_k)=0=\Hom(Y_j,Y_k)$. This is clear if $j,k$ are neither of them in $J_3(i)\cup \{i\}$, since those objects have not changed. If both $j,k\in J_3(i)$, then this follows from the fact that sending $Z\to m_{X_i}(Z)$ defines an equivalence of categories.
If $j\in J_3(i)$ and $k\not \in J_3(i)\cup \{i\}$, it follows by obtaining the $\Hom$ long exact sequence from (\ref{braid-ex}). When one of $j$ or $k$ equals $i$, and the other is not in $J_3(i)$, it is clear. When $j\in J_3(i)$ and $k=i$, the $\Hom$ long exact sequence shows that $\Ext^1(Y_j,Y_k)=0$, and thus no other $\Ext$ group can be nonzero by Lemma \ref{BRT-lemma}.   

We next show that the classes of $[Y_i]$ are the $c$-vectors $c_i^t$.
Let $C'$ be the matrix whose columns are $c_i^{t'}$ (ordered by $\prec^{t'}$), and $C$ the matrix whose columns are the vectors $[Y_i]$ (ordered by $\prec^t$).
Thus $U^{t'} = C'^T U^{t_0} C'$, where $U^{t_0}$ is the companion matrix of $B^{t_0}$.
Suppose that $X_i$ is in the $\tau(i)$th position.
Rewriting Lemma~\ref{lem:run of sigmas ExceptionalSeq} in terms of $C, C'$, we see that 
$C = C'(I + F) J \pi$,
where 
\begin{itemize} 
  \item $I$ is the $n \times n$ identity matrix, 
  \item $F$ is the matrix whose only nonzero entries are in row $\tau(i)$ (which are equal to $-b_{ki}$ for $i \prec k \preceq j$), 
  \item $J$ is the diagonal matrix with $1$s on the diagonal except in the $\tau(i)$th entry which is $-1$, and 
  \item $\pi$ is the permutation associated to our braid moves.
\end{itemize}
(See also Lemma~\ref{lem:run of sigmas U})
Comparing to Definition~\ref{def:mutation}, we see that $C' (I + F) J$ is exactly the matrix whose columns are the $c$-vectors of $t$.

Finally, we prove (\ref{recover-b-eq}) for $t$. 
By Proposition~\ref{prop:def U}, equation (\ref{recover-b-eq}) for $t$ is equivalent to stating that $U^t = (\langle c_i^t, c_j^t \rangle)_{ij}$ is a companion matrix of $B^{t}$.
Because $(X^{t'}_k, \prec^{t'})$ is $t'$-acceptable, we have that $U^{t'}$ is a companion matrix of $B^{t'}$. 
Thus by Theorem~\ref{thm:proper mutation braid group}, $$U^t = \pi^{-1} J (I+F)^T U^{t'} (I + F) J \pi = C^T U^{t_0} C = \langle c_i^t, c_j^t \rangle$$ is a companion matrix of $B^t$. 
So $(Y_k, \prec)$ is $t$-acceptable.
\end{proof}

\begin{remark}
In \cite{N}, a different combinatorial description for the totally proper linear ordering of a \emph{skew-symmetric} $B^t$ was provided in terms of \emph{red and green} vertices. 
Red vertices correspond to objects $X_i$ in $\Sigma^{-1}(\mod A )$, while green vertices correspond to objects in $\mod A$.
The pairing of two distinct exceptional objects in $\mod A$ (resp. $\Sigma^{-1}(\mod A )$) is non-positive.
Thus every oriented cycle in the corresponding quiver includes both red and green vertices, and so we get a linear ordering of $B^t$ by concatenating a linear extension of the green vertices and a linear extension of the red vertices. 
This same combinatorial description can be used to recover $\prec^t$ for an acyclic skew-symmetrizable matrix $B^{t_0}$.
\end{remark}

\section{Important classes of finite mutation type matrices}
\label{sec:finite type}

In this section we study two important classes of finite mutation type matrices: the exceptional skew-symmetrizable, non-skew-symmetric cases from the classification of finite mutation type matrices \cite{FST}, and the finite type skew-symmetrizable, non-skew-symmetric cases (which correspond to non-simply-laced Dynkin diagrams). 

\subsection{Exceptional finite-mutation-type matrices are (mostly) totally proper}

Felikson, Shapiro, and Tumarkin showed that skew-symmetrizable, non-skew symmetric finite mutation type matrices are either decomposable in a certain sense, or belong to one of seven mutation equivalence classes \cite[Theorem 5.13]{FST}. Of the seven mutation equivalence classes, three are acyclic, and thus admit totally linearly proper orderings by Theorem \ref{thm:acyclic totally proper}. In this subsection, we demonstrate that the four non-acyclic cases also admit totally proper cyclic orders. Matrices representing each of these classes can be found in \cite[Table 6.3]{FST}.

The classification of skew-symmetric finite mutation type matrices also has a list of 11 exceptional classes, of which five are not acyclic \cite{FST0}. Of these, three are totally proper and two are not, see \cite[Proposition~16.12]{FN}.

\begin{example}
\label{eg:G33}
The matrix
$$G^{(3,3)}_2 = \begin{pmatrix}
0 & -1 & 2 & -1 \\
1 & 0 & -1 & 0 \\
-2 & 1 & 0 & 1 \\
3 & 0 & -3 & 0
\end{pmatrix}$$
is totally proper with linear ordering $1\prec3\prec2\prec4$. 
Up to isomorphism, cyclic shifts and wiggle equivalence, this matrix has $2$ proper mutation equivalent linearly ordered matrices. 
A (non-isomorphic, but still proper-mutation-equivalent) other representative is the matrix
$$\mu_1(G^{(3,3)}_2) = \begin{pmatrix}
0 & 1 & 1 & -1 \\
-1 & 0 & 1 & 0 \\
-1 & -1 & 0 & 1 \\
3 & 0 & -3 & 0
\end{pmatrix}$$
with linear ordering $3\!\prec2\!\prec1\!\prec4$.
The Alexander polynomial is $$\Delta_{G^{(3,3)}_2}(t) = (t^2-1)^2.$$
\end{example}

\pagebreak[2]

\begin{example}
\label{eg:G11}
The matrix
$$G^{(1,3)}_2 = \begin{pmatrix}
0 & 1 & 0 & 0 \\
-1 & 0 & 3 & -3 \\
0 & -1 & 0 & 2 \\
0 & 1 & -2 & 0
\end{pmatrix}$$
is totally proper with linear ordering $1\prec3\prec2\prec4$.
The Alexander polynomial is $\Delta_{G^{(1,3)}_2}(t) = t^4 + 13t^3 - 24t^2 + 13t + 1$.
\end{example}

\begin{example}
\label{eg:F12}
The matrix
$$ F^{(1,2)}_4 = 
\begin{pmatrix}
0 & 1 & 0 & 0 & 0 & 0 \\
-1 & 0 & 1 & 0 & 0 & 0 \\
0 & -1 & 0 & 2 & -2 & 0 \\
0 & 0 & -1 & 0 & 2 & -1 \\
0 & 0 & 1 & -2 & 0 & 1 \\
0 & 0 & 0 & 1 & -1 & 0
\end{pmatrix}$$
is totally proper with linear ordering $1\prec2\prec3\prec6\prec4\prec5$. The Alexander polynomial is $\Delta_{F_4^{(1,2)}}(t) = t^6 - t^4 - t^2 + 1$.
\end{example}

\begin{example}
\label{eg:F11}
The matrix
$$ F^{(1,1)}_4 = 
\begin{pmatrix}
0 & 1 & 0 & 0 & 0 & 0 \\
-1 & 0 & 1 & -1 & 0 & 0 \\
0 & -1 & 0 & 2 & -1 & 0 \\
0 & 1 & -2 & 0 & 1 & 0 \\
0 & 0 & 2 & -2 & 0 & -1 \\
0 & 0 & 0 & 0 & 1 & 0
\end{pmatrix}$$
is totally proper with linear ordering $1\prec2\prec3\prec6\prec4\prec5$.
The Alexander polynomial is $\Delta_{F^{(1,1)}_4}(t) = (t^3+1)^2$.
\end{example}

\subsection{Finite cluster type skew-symmetrizable and non skew-symmetric matrices}
In this subsection, for each mutation equivalence class of skew-symmetri\-zable, non-skew-symmetric matrices of finite cluster type, we give a totally proper order on a representative and calculate the Alexander polynomial.
For the skew-symmetric cases, see \cite[Theorem 15.3]{FN}.

\begin{example}
The matrix $G_2$:
$$\begin{pmatrix}
0 & 3 \\ -1 & 0
\end{pmatrix}$$
is totally proper as a special case of Example~\ref{eg:2 vertex totally proper}.
Note that all linear orderings of the indices are equivalent up to cyclic shifts.
The Alexander polynomial is $\Delta_{G_2}(t) = t^2 + t + 1.$
\end{example}

\begin{example}
The matrices of Dynkin type $B_n$ and $C_n$ both have totally proper orderings, with upper triangular companions:
$$ \begin{pmatrix}
 1 & -1 & 0 & 0 & 0 \\
 0 & 1 & \ddots & 0 & 0 \\
 0 & 0 & \ddots & -1 & 0 \\
 0 & 0 & 0 & 1 & -2 \\
 0 & 0 & 0 & 0 & 2
 \end{pmatrix}, \quad 
 \begin{pmatrix}
 2 & -2 & 0 & 0 & 0 \\
 0 & 2 & \ddots& 0 & 0 \\
 0 & 0 & \ddots & -2 & 0 \\
 0 & 0 & 0 & 2 & -2 \\
 0 & 0 & 0 & 0 & 1
 \end{pmatrix}.$$
 Both classes of matrices have diagrams which are \emph{trees} (meaning their unoriented graphs have no cycles).
 Thus all linear orderings are equivalent up to wiggles and cyclic shifts.
 The corresponding Alexander polynomials are both $\Delta(t)=t^n - 1$ (though they are distinguished by their skew-symmetrizing matrix $D$).
\end{example}

\begin{example}
The matrix of $F_4$ has a totally proper ordering, with upper triangular companion:
$$ \begin{pmatrix}
1 & -1 & 0 & 0 \\
0 & 1 & -2 & 0 \\
0 & 0 & 2 & -2 \\
0 & 0 & 0 & 2
\end{pmatrix}$$
and Alexander polynomial $\Delta_{F_4}(t)=t^4 - t^2 + 1$.
\end{example}

\section{Folding and linearly ordered matrices}
\label{sec:folding}

We now describe the folding operation on skew-symmetric matrices, which produces a skew-symmetrizable matrix. 
In important cases, mutations of the skew-symmetrizable matrix correspond to sequences of mutations of the original skew-symmetric matrix. 
We show that this phenomena lifts to proper mutations of linearly ordered matrices in Theorem~\ref{thm:globally foldable and totally proper}.

\begin{definition}[{\cite[Definition 4.4.1]{FWZ}}]
\label{def:folding}
Let $B = (b_{ij})$ be an $n \times n$ skew-symmetric matrix and $\pi$ a permutation of $n$. 
We say $B$ is $\pi$-admissible if:
\begin{enumerate}
\item $b_{ij} = b_{\pi(i) \pi(j)}$;
\item if $i$ and $j$ are in the same $\pi$ orbit, then $b_{ij}=0$;
\item if $i$ and $j$ are in the same $\pi$ orbit, and $k$ is any other index, then $b_{ik} = b_{jk}$.
\end{enumerate}
Label the orbits of $\pi$ by $\mathcal{O}_1, \ldots, \mathcal{O}_m$. 
Let $G$ be the $m \times n$ matrix with a $1$ in the entries $i',j$ such that $j \in \mathcal{O}_{i'}$.
Choose an element $i_{j'}$ from each orbit $\mathcal{O}_{j'}$.
Let $H$ be the $m \times n$ matrix with a $1$ in the $j', i_{j'}$ position, and $0$ otherwise. 
Then the \emph{folding} of $B$ by $\pi$ is the skew-symmetrizable matrix $B_\pi = G B H^T$.

Let $\mathcal{O} = \{i_1, \ldots, i_k\}$ denote a $\pi$ orbit. 
We define the corresponding mutation operation $\mu_{\mathcal{O}} = \mu_{i_1} \circ \cdots \circ \mu_{i_k}$.
Note that if $B$ is $\pi$-admissible, then all of the mutations $\mu_{i_k}$ commute with each other, and so $\mu_{\mathcal{O}}$ is well defined.
\end{definition}

\begin{remark}
For a $\pi$-admissible matrix $B$, each single mutation $\mu_{\mathcal{O}}$ of the folded matrix $B_\pi$ corresponds to the sequence of (commuting) mutations $\mu_{\mathcal{O}}$ in $B$.
However, in general a sequence of mutations of $B_\pi$ may not correspond to any sequence of mutations in $B$.
See \cite[Example~4.4.6]{FWZ}.
\end{remark}

\begin{definition}[{\cite[Definition 4.4.9]{FWZ}}]
\label{def:globally foldable}
A $\pi$-admissible skew-symmetric matrix $B$ is \emph{globally foldable} if for every sequence of (not necessarily distinct) orbits $\mathcal{O}_1, \ldots, \mathcal{O}_k$ of $\pi$, the matrix $\mu_{\mathcal{O}_k} \circ \cdots \circ \mu_{\mathcal{O}_1} (B)$ is $\pi$-admissible. 
\end{definition}

We generalize these notions to linearly ordered matrices in Definitions~\ref{def:folding LOM},~\ref{def:folding proper LOM} and~\ref{def:globally foldable LOM}.

\begin{definition}
\label{def:folding LOM}
We say a linearly ordered matrix $(B, \prec)$ is $\pi$-admissible if $B$ is $\pi$-admissible and there is a wiggle-equivalent linear order $\prec'$ of $\prec$ such that each orbit of $\pi$ is an interval in $\prec'$. 
The linear ordering $\prec'$ induces a linear ordering $\prec_\pi$ on the folding of $B$. 
We call $(B_\pi, \prec_\pi)$ the \emph{folding} of $(B, \prec)$.
\end{definition}

\begin{definition}
\label{def:folding proper LOM}
We say an orbit $\mathcal O = \{i_1, \ldots, i_k\}$ is \emph{proper} if each $i_j$ is proper in $(B, \prec)$.
We define $\mu_{\mathcal O}^{+} = \mu^{+}_{i_i} \circ \cdots \circ \mu^{+}_{i_k}$ (we similarly define $\mu_{\mathcal O}^{-} = \mu^{-}_{i_i} \circ \cdots \circ \mu^{-}_{i_k}$).
Note that $\mu_{\mathcal O}^{\pm}$ is uniquely defined up to wiggles, assuming condition $(\pm)_{\mathcal O}$ from Proposition~\ref{prop:block proper char}.
A sequence of (not necessarily distinct) orbits $\mathcal O_1, \ldots, \mathcal O_k$ is proper if there is a choice of signs $\epsilon_1, \ldots, \epsilon_k$ such that each mutation in $\mu_{o_k}^{\epsilon_k} \circ \cdots \circ \mu_{o_1}^{\epsilon_1}(B,\prec)$ is proper.
\end{definition}

\begin{lemma}
\label{lem:proper folds}
Let $(B, \prec)$ be $\pi$-admissible.
An orbit $\mathcal O$ is proper if and only if the index $\mathcal O$ is proper in $(B_\pi, \prec_\pi)$.
\end{lemma}

\begin{definition}
\label{def:globally foldable LOM}
A $\pi$-admissible skew-symmetric matrix $(B, \prec)$ is \emph{globally foldable} if for every proper sequence of  orbits $\mathcal O_1, \ldots, \mathcal O_k$ of $\pi$, the matrix $\mu_{\mathcal O_k} \circ \cdots \circ \mu_{\mathcal O_1} (B, \prec)$ is $\pi$-admissible. 
\end{definition}

If a linearly ordered matrix is globally foldable, then being totally proper is preserved under folding.
The following is immediate from the definitions and Lemma~\ref{lem:proper folds}.

\begin{theorem}
\label{thm:globally foldable and totally proper}
Suppose $(B, \prec)$ is globally foldable with respect to $\pi$ and $(B,\prec)$ is (linearly) totally proper. 
Then $(B_\pi, \prec_\pi)$ is (linearly) totally proper. 
\end{theorem}

It is relatively easy to establish that a globally foldable matrix lifts to a globally foldable linearly ordered matrix.

\begin{theorem}
\label{thm:global folding lifts}
Suppose that $(B, \prec)$ is a linearly ordered matrix.
If $(B, \prec)$ is $\pi$-admissible and $B$ is globally foldable then $(B, \prec)$ is globally foldable.
\end{theorem}

\begin{proof}
It suffices to check that $\mu^{+}_o(B,\prec)$ is $\pi$-admissible for some proper orbit $o$. 
By global foldability of $B$, the matrix $\mu_{\mathcal O}(B)$ is $\pi$-admissible. 
We may assume that each orbit forms an interval in $<$.
Let $i$ be an index in $\mathcal O$. 
Then proper mutation $\mu_i^{+}$ sends $\prec$ to a new linear order, say with $i$ now between indices $j$ and $k$.
Note that $b_{ji} \geq 0$ and $b_{ik} \geq 0$.
If $j$ and $k$ belong to the same $\pi$ orbit (not necessarily $o$), then because $(B, \prec)$ is $\pi$-admissible we must have $b_{ji} = b_{ik} = 0$.
So without loss of generality we may assume that $j,k$ belong to different orbits (by wiggling $i$ up the linear ordering repeatedly).

Because $(B, \prec)$ is $\pi$-admissible, the signs of the rows of any two indices in $\mathcal O$ agree.
Thus, up to wiggle equivalence, the proper mutation $\mu_{\mathcal O}^+$ sends each index in $\mathcal O$ to the interval between $j$ and $k$, and leaves the relative order of all other indices the same.
So each orbit is again an interval in the mutated linear ordering, as desired.
\end{proof}

\begin{remark}
Every acyclic skew-symmetrizable matrix can be obtained by folding an acyclic skew-symmetric matrix \cite[Theorem 4.47]{D}. 
Thus all such matrices are totally proper by \cite[Theorem~1.1]{N}.
This gives a second proof of Theorem~\ref{thm:acyclic totally proper}.
\end{remark}

\begin{remark}
Every mutation-finite matrix arises as foldings of mutation-finite skew-symmetric matrices \cite{FST}.
Thus any of these quivers whose unfolding is totally proper is itself totally proper.
\end{remark}

\section{Additional families of matrices which are totally proper}
\label{sec:more totally proper}

In this section we collect further examples of totally proper matrices. 

All $n \times n$ matrices with $n \leq 2$ are acyclic, and thus totally proper by Theorem~\ref{thm:acyclic totally proper}.
The next interesting case is $3 \times 3$ matrices which are not mutation-acyclic. 

\begin{proposition}
Let $(B, \prec)$ be a proper $3 \times 3$ skew-symmetrizable matrix.
Then $B$ is totally proper.
\end{proposition}

\begin{proof}
We argue that any proper mutation $\mu_i(B)$ produces another proper matrix.
By Theorem~\ref{thm:acyclic totally proper}, we may assume $B$ and $\mu_i(B)$ are not acyclic.
Thus $K(B)$ is a complete oriented cycle, which only has three proper linear orderings (all equivalent up to cyclic shifts).
Without loss of generality, say $1\rightarrow 2\rightarrow 3 \rightarrow 1$ in $K(B)$, $i=2$ and our order is $1 \prec 2 \prec 3$.
Then the linear order of $\mu^-_i(B, \prec)$ is $2 \prec' 1 \prec' 3$ with $3 \rightarrow 2 \rightarrow 1$ and, as $\mu_i(B)$ is not acyclic, thus $1 \rightarrow 3$. 
So we see $\mu^-_i(B,\prec)$ is again proper.
\end{proof}

Essentially the same argument (using $\mu^+_i$ instead of $\mu^-_i$ in some of the cases) shows that we never need a cyclic shift to make a vertex proper:

\begin{corollary}
Let $(B, \prec)$ be a proper $n \times n$ skew-symmetrizable matrix with $n \leq 3$.
Then $B$ is totally linearly proper.
\end{corollary}

\subsection{Complete and vortex-free quivers}

The following orientations of a quiver play a prominent role in \cite{FN}.

\begin{definition}[{\cite[Definition~13.1]{FN}}]
\label{def:vortex}
A \emph{vortex} is a $4$-vertex directed graph that is complete, has one sink/source vertex, and has an oriented 3-cycle.
A linearly ordered matrix $B$ is called a \emph{vortex} if its simple directed graph $K(B)$ is.
We say $B$ \emph{is vortex-free} if no induced subgraph of $K(B)$ is a vortex.
\end{definition}

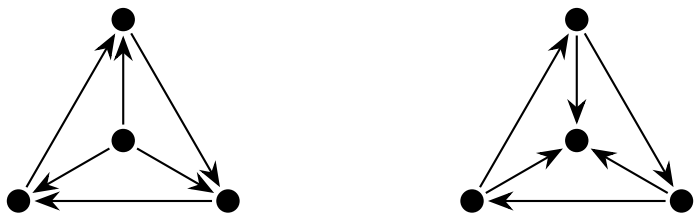
\begin{figure}
\begin{center}
\begin{tikzpicture}
	\filldraw[black] (0,0)++(90:0.8cm) circle (2pt) node[above] {} coordinate (i);
	\filldraw[black] (0,0)++(-30:0.8cm) circle (2pt) node[ right] {} coordinate (j);
	\filldraw[black] (0,0)++(210:0.8cm) circle (2pt) node[left ] {} coordinate (k);
  \filldraw[black] (0,0) circle (2pt) node[] {} coordinate (l);

	\draw[black, -{Stealth}, shorten >=3pt, shorten <= 3pt] (i) -- (j);
	\draw[black, -{Stealth}, shorten >=3pt, shorten <= 3pt] (j) -- (k);
	\draw[black, -{Stealth}, shorten >=3pt, shorten <= 3pt] (k) -- (i);
	\draw[black, -{Stealth}, shorten >=3pt, shorten <= 3pt] (l) -- (i);
	\draw[black, -{Stealth}, shorten >=3pt, shorten <= 3pt] (l) -- (j);
	\draw[black, -{Stealth}, shorten >=3pt, shorten <= 3pt] (l) -- (k);

  \filldraw[black] (3,0)++(90:0.8cm) circle (2pt) node[above] {} coordinate (i);
	\filldraw[black] (3,0)++(-30:0.8cm) circle (2pt) node[ right] {} coordinate (j);
	\filldraw[black] (3,0)++(210:0.8cm) circle (2pt) node[left ] {} coordinate (k);
  \filldraw[black] (3,0) circle (2pt) node[] {} coordinate (l);

	\draw[black, -{Stealth}, shorten >=3pt, shorten <= 3pt] (i) -- (j);
	\draw[black, -{Stealth}, shorten >=3pt, shorten <= 3pt] (j) -- (k);
	\draw[black, -{Stealth}, shorten >=3pt, shorten <= 3pt] (k) -- (i);
	\draw[black, -{Stealth}, shorten >=3pt, shorten <= 3pt] (i) -- (l);
	\draw[black, -{Stealth}, shorten >=3pt, shorten <= 3pt] (j) -- (l);
	\draw[black, -{Stealth}, shorten >=3pt, shorten <= 3pt] (k) -- (l);
\end{tikzpicture}
\end{center}
\caption{Two vortices.}
\label{fig:vortices}
\end{figure}

\begin{proposition}[{\cite[Corollary~13.3]{FN}}]
\label{prop:proper no vortex}
If $(B, \prec)$ is a proper linearly ordered matrix, then $B$ is vortex-free.
\end{proposition}

\begin{proof}
The proof is identical to \cite[Corollary~13.3]{FN}, and follows from a short case analysis and Proposition~\ref{prop:totally proper hereditary}.
\end{proof}

As a consequence of Theorem~\ref{thm:acyclic totally proper} and Proposition~\ref{prop:proper no vortex}, we have the following corollary.

\begin{corollary}
The diagrams of all mutation-acyclic skew-symmetrizable matrices are vortex-free.  
\end{corollary}

\begin{definition}
  \label{def:mutation-complete and vortex-free}
We say a linearly ordered matrix $B$ is \emph{mutation-complete} if $K(B')$ is complete for every $B'$ mutation equivalent to $B$.
We say $B$ is \emph{mutation-vortex-free} if every mutation equivalent $B'$ does not contain a vortex (Definition~\ref{def:vortex}) in its simple undirected graph $K(B')$.
\end{definition}

\begin{theorem}
Suppose that a cluster is mutation-complete and mutation-vortex-free. 
Then it has a (unique) totally proper cyclic ordering.
\end{theorem}

\begin{proof}
The proof is identical to \cite[Theorem~15.7]{FN}.
\end{proof}

\section{Bilinear forms realizable by exceptional sequences}
\label{sec:bilinear forms for exceptional}
In \cite[Section~6]{N}, it was shown that the mutation invariants of acyclic quivers satisfy certain inequalities.

For example we have:
\begin{proposition}
The Markov invariant of an $n \times n$ skew-symmetric mutation-acyclic quiver is non-negative (and at least $n-1$ if the quiver is connected). 
\end{proposition}

The same observation can be made for the skew-symmetrizable Markov invariant (Definition~\ref{def:markov}).
\begin{proposition}
The Markov invariant of a mutation-acyclic matrix is non-negative.
\end{proposition}

Let us take the $n=3$ skew-symmetric case, and suppose that the diagram of $B = (b_{ij})$ is an oriented cycle with $1 \rightarrow 2 \rightarrow 3 \rightarrow 1$. 
The Markov invariant is then $M_B = b_{12}^2 + b_{23}^2 + b_{13}^2 + b_{12} b_{13} b_{23}$ (note that $b_{13} < 0$).
If $B = U_X^T - U_X$ for a non-crossing exceptional sequence $X = (X_1, X_2, X_3)$, then we have:
\begin{align*}
M_B =& \ext^1(X_1,X_2)^2 + \ext^1(X_1,X_3)^2 + \ext^1(X_2,X_3)^2 \\
&+ \ext^2(X_1,X_2)^2 + \ext^2(X_1,X_3)^2 + \ext^2(X_2,X_3)^2 \\
& - \sum_{i,j,k \in \{1,2\}} (-1)^{i+j+k} \ext^i(X_1,X_2) \ext^j(X_1,X_3) \ext^k(X_2,X_3).
\end{align*}
Here we write $\ext^1(X_1,X_2)$ for $\dim \Ext^1(X_1,X_2)$, and similarly.
If $X$ is only an exceptional sequence, then a similar expression using the pairing $\langle \cdot, \cdot \rangle$ arises.

As we have shown in Theorem~\ref{thm:proper mutation class is in braid orbit}, this quantity is a signed braid group invariant.
By \cite{CB,R} all complete exceptional sequences are related to each other by the framed braid group action $\mathbf B_n \ltimes \mathbb Z^n$. 
Thus we have the following:

\begin{proposition}
Suppose $(X_1, X_2, X_3)$ is a non-crossing exceptional sequence from a finite dimensional path algebra.
Then 
\begin{align*}
M_B =& \ext^1(X_1,X_2)^2 + \ext^1(X_1,X_3)^2 + \ext^1(X_2,X_3)^2 \\
&+ \ext^2(X_1,X_2)^2 + \ext^2(X_1,X_3)^2 + \ext^2(X_2,X_3)^2 \\
& - \sum_{i,j,k \in \{1,2\}} (-1)^{i+j+k} \ext^i(X_1,X_2) \ext^j(X_1,X_3) \ext^k(X_2,X_3) \geq 0.
\end{align*}
\end{proposition}

\begin{example}
Note that at most one of $\Ext^1(X_1,X_2)$ and $\Ext^2(X_1,X_2)$ is nonzero, so for any particular exceptional collection $X$ this is an expression of at most $4$ nonzero terms.
If $\Ext^1(X_1,X_2), \Ext^1(X_2,X_3),$ and $\Ext^2(X_1,X_3)$ are $\neq 0$, then we have
\begin{align*}
M_B=& \ext^1(X_1,X_2)^2 + \ext^1(X_2,X_3)^2 + \ext^2(X_1,X_3)^2 \\ &- \ext^1(X_1,X_2) \ext^2(X_1,X_3) \ext^1(X_2,X_3) \geq 0.
\end{align*}
\end{example}

More generally, we have the following result. 

\begin{theorem}[{Cf.~\cite[Corollary~6.7]{N}}]
\label{thm:invariants and Exceptional sequences}
There are only finitely many orbits of exceptional sequences from a finite dimensional path algebra with a fixed Markov invariant and skew-symmetrizing matrix.
\end{theorem}

\begin{proof}
Choose an exceptional sequence $X$ in the braid group orbit such that the graph $K(U_X^T - U_X)$ is acyclic.
The expression for the Markov invariant of the linearly ordered matrix $U_X^T - U_X$ is increasing as a function in the numbers $-u_{ij}$.
\end{proof}

\subsection*{Acknowledgements}
 H.T. and S.N. were partially supported by NSERC Discovery Grant RGPIN-2022-03960 and the Canada Research Chairs program, grant number CRC-2021-00120.
S.N. was also partially supported by NSF Grant DMS-1929284, and NSF RTG Grant DMS-2039316. 
Portions of this work were completed while S.N. was in residence at ICERM in Providence Rhode Island, as part of the semester program on Categorification and Computation in Algebraic Combinatorics. 
S.N. would also like to thank LACIM for providing an excellent environment for finishing this work.
Thanks to Danielle Ensign for helpful comments on a draft.

\subsection*{AI disclosure}
The free `search-assist' feature on DuckDuckGo found the terminology `framed braid group' in the literature for the wreath product of $\mathbf B_r \ltimes \mathbb{Z}^r$.
AI was otherwise not used for this project.

\end{document}